\documentclass[12pt]{amsart}
\usepackage[margin=1in]{geometry}
\usepackage[T1]{fontenc}
\usepackage[utf8]{inputenc}
\usepackage{amsmath,amsfonts,amsthm,amssymb,bbm}
\usepackage{graphicx,color,dsfont}
\usepackage{enumitem}
\usepackage{fourier}

\newtheorem{theorem}{Theorem}
\newtheorem{lemma}{Lemma}
\newtheorem{proposition}{Proposition}

\newtheorem{corollary}{Corollary}

\newtheorem{claim}{Claim}

\theoremstyle{definition}

\theoremstyle{remark}

\numberwithin{equation}{section}

\newcommand{\vertiii}[1]{{\left\vert\kern-0.25ex\left\vert\kern-0.25ex\left\vert #1
		\right\vert\kern-0.25ex\right\vert\kern-0.25ex\right\vert}}

\renewcommand{\(}{\left(}
\renewcommand{\)}{\right)}

\newcommand{\f}[2]{\frac{#1}{#2}}

\newcommand{\cl}{{\mathcal L}}

\newcommand{\al}{\alpha}

\newcommand{\ga}{\gamma}

\newcommand{\de}{\delta}

\newcommand{\ka}{\kappa}
\newcommand{\la}{\lambda}

\newcommand{\La}{\Lambda}
\newcommand{\si}{\sigma}

\newcommand{\vp}{\varphi}

\newcommand{\rone}{\mathbb R}

\newcommand{\dpr}[2]{\langle #1,#2 \rangle}

\newcommand{\eps}{\epsilon}

\newcommand{\cs}{\mathcal S}
\newcommand{\cg}{\mathcal G}
\newcommand{\cm}{\mathcal M}

\newcommand{\cd}{\mathcal D}

\newcommand{\ch}{\mathcal H}
\newcommand{\cq}{\mathcal Q}
\newcommand{\cp}{\mathcal P}

\newcommand{\p}{\partial}

\newcommand{\beq}{\begin{equation}}
	\newcommand{\eeq}{\end{equation}}
\newcommand{\beqna}{\begin{eqnarray*}}
	\newcommand{\eeqna}{\end{eqnarray*}}
\newcommand{\beqn}{\begin{equation*}}
	\newcommand{\eeqn}{\end{equation*}}
\newcommand{\bp}{\begin{proof}}
	\newcommand{\ep}{\end{proof}}
\newcommand{\bprop}{\begin{proposition}}
	\newcommand{\eprop}{\end{proposition}}
\newcommand{\bt}{\begin{theorem}}
	\newcommand{\et}{\end{theorem}}
\newcommand{\bex}{\begin{Example}}
	\newcommand{\eex}{\end{Example}}
\newcommand{\bc}{\begin{corollary}}
	\newcommand{\ec}{\end{corollary}}
\newcommand{\bcl}{\begin{claim}}
	\newcommand{\ecl}{\end{claim}}
\newcommand{\bl}{\begin{lemma}}
	\newcommand{\el}{\end{lemma}}

\begin{document}

	\title[Traveling waves of the Zakharov-Ito system]
	{On the traveling waves of the Zakharov-Ito system}

	\author{Sevdzhan Hakkaev} 
	\address{Sevdzhan Hakkaev, 
		Department of Mathematics, Faculty of Science, Trakya University, \\ 22030 Edirne, Turkey and \\ Institute of Mathematics and Informatics, \\ Bulgarian Academy of Sciences, Acad. G. Bonchev Str. bl. 8, 1113 Sofia, Bulgaria}
	\email{s.hakkaev@math.bas.bg}
	
	\author[Milena Stanislavova]{\sc Milena Stanislavova}
	\address{Milena Stanislavova, 
		Department of Mathematics, University of Alabama - Birmingham,
		1402 10th Avenue South
		Birmingham AL 35294, USA
	}
	\email{mstanisl@uab.edu}
	
	\author[Atanas G. Stefanov]{\sc Atanas G. Stefanov}
	\address{Atanas G. Stefanov, 
		Department of Mathematics, University of Alabama - Birmingham,
		1402 10th Avenue South
		Birmingham AL 35294, USA.
	}
	\email{stefanov@uab.edu}
	
	\subjclass[2000]{35B35, 35B40, 35G30}
	
	\keywords{traveling waves, stability, Zakharov-Ito system}

	\date{\today}
	
	\thanks{Stefanov is partially supported by DMS-NSF under grant \# 2605398.}

	\subjclass[2010]{Primary 35Q53, 35B35; Secondary 37K45}
	
	\keywords{periodic traveling waves, spectral stability, nonlinear
		wave equation}
	
	\begin{abstract}
 We consider the Zakharov-Ito system, posed either on a periodic interval $[0,2T]$, or on the whole line, and we study its traveling waves and their stability. 
 
 In the periodic case, after passing to a mean zero formulation, the waves are naturally split in two classes, depending on the mean value $b$ of the second component. If $b=0$, the only waves are the semi-simple ones, that is $(\vp,0)$, where $\vp$ is a KdV cnoidal wave. 
 
 If $b\neq 0$, we construct a family of waves with a non-trivial second component, as constrained minimizers of the Hamiltonian, subject to a fixed $L^2$ norm. Due to the lack of compactness in the second variable, this is done via a regularized variational problem and a limiting procedure, which requires a careful analysis of possible concentration. We show that the normalized waves are spectrally stable. For the semi-simple waves, the spectral stability is reduced to an explicit computation in terms of complete elliptic integrals. 
 
 On the whole line, for $b>0$, we construct, by the same variational approach, combined with symmetric decreasing rearrangements, solitary waves, which are homoclinic to the constant state $(a,b)$. Both of their components are bell-shaped, and the waves are spectrally stable.

	\end{abstract}

	\maketitle
	
	\section{Introduction}

	In the present paper, we study the following system
	
	\begin{equation}\label{1.1}
		\left\{ \begin{array}{ll}
			u_{t}+3uu_x+u_{xxx}+vv_x=0\\
			\\
			v_t+(uv)_x=0,
		\end{array} \right., \ \ t\geq 0, \ \ x\in [0,2T] \ \ \textup{or} \ \ \ x\in\rone
	\end{equation}
which is posed either on an interval $[0,2T]$, with periodic boundary conditions, or on the whole line, with homoclinic boundary conditions. The system \eqref{1.1} is Hamiltonian. More precisely, introducing 
\begin{equation}
	\label{12}
	H[u,v]:=\f{1}{2} \int \( u_x^2- u^3-  u v^2\) dx, 
\end{equation}
we have 
$$
\f{\de H}{\de u}=-u_{xx}-\f{3}{2}u^2-\f{1}{2}v^2, \ \ \f{\de H}{\de v}=-uv,
$$
and \eqref{1.1} takes the form 
$$
\begin{cases}
	u_t=\p_x \f{\de H}{\de u}, \\
	v_t=\p_x \f{\de H}{\de v}. 
\end{cases}
$$
Consequently, the classical solutions of \eqref{1.1} conserve the Hamiltonian $H[u,v]$, the momentum and the masses, 
\begin{equation}
	\label{14}
	P[u,v]:=\f{1}{2}\int \(u^2+v^2\) dx, \ \ \int u(t,x) dx, \ \ \int v(t,x) dx. 
\end{equation}
The system \eqref{1.1} was discovered by Zakharov, \cite{Za}, and Ito, \cite{Ito}, and it is commonly referred to as the Zakharov-Ito system. Ito, \cite{Ito}, showed that it possesses infinitely many symmetries and conservation laws, and that its symmetries generate a hierarchy of Hamiltonian systems. In fact, the system is completely integrable. We refer to \cite{BP} for its Lax representation, to \cite{BCV} for a zero curvature representation, a bi-Hamiltonian structure and the Liouville integrability of the associated hierarchy, and to \cite{WTY} for action-angle variables and conservation laws, expressed in terms of the scattering data. From the physical point of view, \eqref{1.1} (in a slightly more general form, which includes an additional term $-4k u_x$ in the first equation, with $k$ related to the constant vorticity of the background flow) arises as an asymptotic model for shallow water waves over a linear shear current, \cite{Iv, DI2}. In this context, $u$ is the depth-averaged horizontal velocity, while $v$ is related to the free surface elevation. It couples the Korteweg-de Vries equation for $u$ with a continuity equation for $v$, and of course, it reduces to the KdV equation 
$$
u_t+3uu_x+u_{xxx}=0,
$$
when $v\equiv 0$. It is worth pointing out that the second equation in \eqref{1.1} has no dispersion, so that \eqref{1.1} is of mixed dispersive-hyperbolic type, and no smoothing effect for $v$ is to be expected.

 On the whole line, Wu, Liu and Guo, \cite{WLG}, have established the local well-posedness of \eqref{1.1} in $H^s(\rone)\times H^s(\rone)$, $s>\f{3}{2}$, and the global well-posedness for $s\geq 2$, together with the orbital stability of the KdV-type solitary waves $(\vp_c,0)$ in $H^1(\rone)\times L^2(\rone)$, see also \cite{LY}. For completeness, we provide a short self-contained proof of local well-posedness in $H^2\times H^2$, which applies both in the periodic case and on the whole line, see Proposition \ref{prop:5} below.

The traveling waves of \eqref{1.1} on the real line have been studied in \cite{DI1, DI2, Wen}, and they have been classified in \cite{WZL}, via a phase plane analysis of the associated Hamiltonian system, where it is shown that only periodic waves and unimodal waves (including the solitary waves) are present.  

Let us comment on the relation between the results of \cite{WZL} and the present work. In both cases, the second equation of the profile system integrates to an algebraic relation, which expresses the second component of the wave through the first one, see \eqref{2.4} below. Thus, the waves with a non-trivial second component necessarily satisfy a non-degeneracy condition of the type $c-a-\vp\neq 0$, which we recover in \eqref{110} below. For every wave speed, the periodic waves in \cite{WZL} form a three parameter family (up to translations), constructed by inverting a quadrature in the phase plane. In particular, the normalized waves constructed in Theorem \ref{theo:20} below belong to this family, while the semi-simple waves of Theorem \ref{theo:10}, which solve the KdV equation, are trivial in the terminology of \cite{WZL}. Our approach is different, as we fix the period $2T$ and the mean values $a, b$ of the wave, and we construct the waves variationally, as constrained minimizers of \eqref{40}. It is exactly this variational characterization which provides their spectral stability - a question left open in \cite{WZL}. 

The recent work of Luo and Yang, \cite{LY}, is closely related to our results on the whole line. They consider \eqref{1.1} on $\rone$, with the boundary conditions $u\to 0$, $v\to 1$ as $|x|\to \infty$, which, in our notation, is the case $a=0$, $b=1$. Note that the scaling 
\begin{equation}
	\label{914}
	(u,v)\to \(\mu^2 u(\mu^3 t, \mu x), \mu^2 v(\mu^3 t, \mu x)\)
\end{equation}
preserves \eqref{1.1}, and it maps the background state $(a,b)$ into $(\mu^2 a, \mu^2 b)$. Thus, the case $b>0$ may always be reduced to $b=1$, but the ratio $\f{a}{b}$ remains a true parameter for the problem. 

In \cite{LY}, the profile system is reduced, via the relation $\psi=\f{\vp}{c-\vp}$, to a scalar Newton type equation, which is then analyzed in the phase plane. It is shown that solitary waves exist if and only if $c>1$ or $-1<c<0$, and that they are smooth, even and unique up to translations. For $c>1$, the waves are orbitally stable in $H^1(\rone)\times L^2(\rone)$. This is proved by means of the Grillakis-Shatah-Strauss theory, \cite{GSS}, where the convexity of the associated Lyapunov function is verified through an explicit quadrature. In addition, the orbital stability of trains of well-separated solitary waves is also established. The proof proceeds in the spirit of the work of Martel, Merle and Tsai on the generalized KdV equation. For $-1<c<0$, the linearized operator has a negative band of essential spectrum, and the stability of these waves is left open in \cite{LY}. 

Our approach in Theorem \ref{d:theo:20} is different, and it is complementary to \cite{LY}. Namely, we fix the $L^2$ norm $\la$ and the background state $(a,b)$, with $a\in \rone$ arbitrary, and we construct the waves variationally, as constrained minimizers of \eqref{d:40}, without the use of explicit formulas. The variational characterization yields directly the spectral stability, via the criterion of \cite{HHS1}, and it requires neither the uniqueness of the waves, nor the convexity of the Lyapunov function. Our waves satisfy $c-a-\vp>0$ and $c>2a+\sqrt{a^2+b^2}$, see Lemma \ref{d:le:30}. This would be  exactly the positivity of the essential spectrum of the operator $\ch$ in \eqref{d:5.3}, if it had a dispersion in the second variable.  So, for $a=0$, $b=1$, they belong to the branch $c>1$ in \cite{LY}, and by the uniqueness result there, they coincide with the waves of \cite{LY}, with speed $c=c(\la)$. On the other hand, the branch $-1<c<0$ is not produced by our variational construction. Finally, we are not aware of results for the periodic waves of \eqref{1.1}, other than the phase plane classification in \cite{WZL}.

 The plan for our paper is as follows. In Section \ref{sec:per}, we pass to a mean zero formulation of the periodic problem. We show that, for $b=0$, the only waves are the semi-simple ones, $(\vp,0)$, and we state our main result for them, Theorem \ref{theo:10}. For $b\neq 0$, there is another family - the normalized waves, and Theorem \ref{theo:20} contains the main result for these waves.
 
  In Section \ref{sec:22}, we state our main result for the waves on the whole line, which are homoclinic to a constant state, see Theorem \ref{d:theo:20}. In Section \ref{sec:2}, we first establish, in Proposition \ref{prop:5}, the local well-posedness of \eqref{1.1} in $H^2\times H^2$, both in the periodic setting and on the real line, with a time of existence $T^*\sim \|(u_0,v_0)\|_{H^2}^{-1}$. The proof is by the energy method, applied to a parabolic regularization of \eqref{1.1}. We then collect the two abstract tools that we need, namely a criterion for the spectral stability of KdV-like eigenvalue problems, due to \cite{HHS1}, and a formula for the Morse index of a self-adjoint operator, restricted to a subspace of finite co-dimension. 
  
  In Section \ref{sec:3}, we construct the normalized waves as constrained minimizers of \eqref{40}, and we prove Theorem \ref{theo:20}. Due to the lack of compactness in the $v$ variable, we work with a regularized problem and we pass to the limit $\eps\to 0+$. The main difficulty there is to rule out concentration of $\psi_\eps^2$, which in turn relies on the strict inequality $c-a-\vp>0$. The spectral stability then follows from the minimization property, which yields $\ch|_{\{\Phi\}^\perp}\geq 0$. 
  
  In Section \ref{sec:4}, we prove Theorem \ref{theo:10}, that is the stability of the semi-simple waves. By the criterion of Section \ref{sec:2}, matters reduce to $n(\cl)=1$ and $\dpr{\cl^{-1}\vp}{\vp}<0$. The first property follows from the spectral theory of the Lam\'e operator, while for the second one, we compute $\cl^{-1}\vp$ explicitly, by the variation of constants formula, which reduces $\dpr{\cl^{-1}\vp}{\vp}$ to some explicit integrals of Jacobi elliptic functions. 
  
  Finally, in Section \ref{sec:5}, we prove Theorem \ref{d:theo:20}. The construction follows the one in Section \ref{sec:3}, with two new ingredients. First, the symmetric decreasing rearrangement allows us to work with bell-shaped functions, which takes care of the translation invariance. Second, the possible loss of mass at infinity is ruled out by the strict inequality $m(\la)<\mu_0\la$, where $\mu_0$ is the bottom of the spectrum of the linear part, together with the strict monotonicity of $\la\to m(\la)-\mu_0\la$.

\section{Periodic waves - construction and main results}
\label{sec:per}

As  the Zakharov-Ito system \eqref{1.1} preserves $\int u(t,x) dx$ and $\int v(t,x) dx$, it makes sense to pass to a mean zero formulation, by introducing two extra parameters. Indeed, by changing to mean zero functions as follows  
$$
u\to a+u, \ \ v\to b+v,\ \ a=\f{1}{2T}\int_0^{2T} u_0(x) dx, \ \ b=\f{1}{2T}\int_0^{2T} v_0(x) dx,
$$
we obtain the equivalent system 
\begin{equation}\label{10}
	\left\{ \begin{array}{ll}
		u_{t}+3 a u_x+b v_x+3uu_x+u_{xxx}+vv_x=0\\
		\\
		v_t+a v_x+b u_x+(uv)_x=0,
	\end{array} \right., \ \ t\geq 0, \ \ x\in [0,2T].
\end{equation}
where now $\int u(t,x) dx=\int v(t,x) dx=0$.  
We now describe the relevant profile system. 
We look for solutions in the form $u(t,x)=\varphi(x-ct)$, $v(t,x)=\psi(x-ct)$. Plugging this ansatz in \eqref{10}, we obtain
\begin{equation}\label{2.3}
	\left\{ \begin{array}{ll}
		(3a-c)\varphi'+b \psi'+3\varphi\varphi'+\varphi'''+\psi\psi'=0\\
		\\
		(a-c)\psi'+b \vp'+(\varphi\psi)'=0. \end{array} \right.
\end{equation}
Integrating once, we get
\begin{equation}
	\label{2.4}
	\left\{ \begin{array}{ll}
		(3a-c)\varphi+b \psi+\frac{3}{2}\varphi^2+\varphi''+\frac{1}{2}\psi^2=M\\
		\\
		(a-c+\vp)\psi+b \vp=N, \end{array} \right., \ \ x\in [0,2T]
\end{equation}
where $M$ and $N$ are constants of integration. Recall however that in reducing to \eqref{10}, we have specialized to waves 
$$
(\vp, \psi): \int \vp(x) dx=\int \psi(x) dx=0,
$$ 
which now depend on three independent parameters, namely  $a, b\in \rone, T>0$. 

We now consider two separate cases, namely $b=0$ and 
$ b\neq 0$. 
\subsubsection{The case $b=0$ - semi-simple waves}
Assuming $\vp\in H^2_0[0,2T]$, the system \eqref{2.4} reduces to 
\begin{equation}
	\label{180}
	\left\{ \begin{array}{ll}
		(3a-c)\varphi  +\frac{3}{2}\varphi^2+\varphi''+\frac{1}{2}\psi^2=M\\
		\\
		(a-c+\vp)\psi =N, \end{array} \right., \ \ x\in [0,2T]
\end{equation}
Let us show right away that the case $N\neq 0$ leads to a contradiction. Indeed, in this case $a-c+\vp(x)\neq 0$ for all $x\in [0,2T]$, whence 
$$
\psi(x)=\f{N}{a-c+\vp(x)}.
$$
By the continuity of $\vp$, this implies that either $a-c+\vp(x)>0$ or $a-c+\vp(x)<0$. Either way, $\psi$ preserves its sign over $[0,2T]$, in contradiction with $\int_0^{2T} \psi dx=0$. 

So, it remains to consider the case $N=0$. Then, the second equation in \eqref{180} means that either $\psi(x)=0$ or $a-c+\vp(x)=0$. Denote accordingly, 
$$
W=\{x\in [0,2T]: \vp(x)=c-a\}, \ \ 
W^c=\{x\in [0,2T]: \vp(x)\neq c-a\}\subseteq \{x\in [0,2T]: \psi(x)=0\}. 
$$
At this point, recall the following lemma, due to Stampacchia, \cite{St}, see also \cite[Lemma 7.7]{GT} and \cite[Theorem 6.19]{LL}.
	\begin{lemma}
	\label{le:7}
	Let $f\in W^{1,1}(I)$, where $I$ is an interval. Then, for every constant $c$, $f'(x)=0$ for a.e. $x$ in the level set $\{y\in I: f(y)=c\}$. 
\end{lemma}

Going back to \eqref{180}, specifically the first equation there, consider $x\in W$, a level set for $\vp(x)$. We have by Lemma \ref{le:7}, that $\vp'(x)=0$ a.e. on $W$. Consequently, the full measure subset 
$$
W_1=\{x\in W: \vp'(x)=0\}\subset W
$$
becomes a level set for $\vp'$ and consequently $\vp''(x)=0$ for a.e. $x\in W_1$, say on a subset $W_2\subset W_1$ of full measure. Thus, the first equation in \eqref{180}, becomes an algebraic equation for $\psi$, namely 
$$
 \psi^2(x)=2M - 2(3a-c)(c-a) - 3 (c-a)^2=:K^2, x\in W_2.
$$
Thus, $\psi(x)=\pm K$ a.e. on $W$. Thus, $W$ splits into disjoint sets, $W=W^-\cup W^+$, so that 
$$
\psi(x)=\left\{
\begin{array}{cc}
	K & x\in W^- \\
	-K & x\in W^+ \\
	0 & x\in W^c.
\end{array}
\right.
$$
Note that $W^c$ is an open set, and such a function is not continuous, unless $K=0$, whence $\psi(x)=0$. This is the case of semi-simple waves. Also, along the way, we have established the following fact. 
\begin{proposition}
	\label{prop:58} 
	Regarding the traveling waves of the system \eqref{180}, assume that $\psi\in C[0,2T]$, while $\vp\in C^2[0,2T]$. If, in addition, $\int_0^{2T} \psi(x) dx=0$, then $\psi\equiv 0$. 
	
	In other words, the only possibility of waves with $\int_0^{2T} \psi(x) dx=0$ are the semi-simple waves, $(\vp, 0)$. 
\end{proposition}
	
	\subsection{Construction of the semi-simple waves}
	
If $\psi=0$, we convert back to the original system \eqref{1.1}, and we consider $u=\vp(x-ct)$, $v=0$ (that is, we do not normalize the mean value of $\vp$). This reduces to the single equation 
	\begin{equation}\label{2.1}
		-c\varphi'+3\varphi\varphi'+\varphi'''=0.
	\end{equation}
	Integrating once, we get
	\begin{equation}\label{2.2}
		-c\varphi+\frac{3}{2}\varphi^2+\varphi''=0.
	\end{equation}
Multiplying by $\vp'$ and integrating again leads us to Newton's equation 
	\begin{equation}
		\label{2.2a}
		\varphi'^2=-\varphi^3+c\varphi^2+a,
	\end{equation}
	where $a$ is a constant of integration. 
	
	For simplicity, {\it we only consider strictly positive waves $\vp$}. Hence, without loss of generality, 
	$$
	0<\vp_0=\min_{-T\leq x\leq T}  \varphi(x)<\vp_1=\max_{-T\leq x\leq T}  \varphi(x) 
	$$
	 and  these are two of the zeros of the cubic polynomial $-\rho^3+c\rho^2+a$.  Moreover, there is a third real root, say $\vp_-$. So, 
	\begin{equation}\label{2.2b}
		\varphi'^2=(\varphi_1-\varphi)(\varphi-\varphi_0)(\varphi -\varphi_-).
	\end{equation}
	By Vieta's formulas, we obtain 
	\begin{equation}\label{2.2c}
		\left\{ \begin{array}{ll}
			\varphi_-+\varphi_0+\varphi_1=c\\
			\\
			\varphi_-\varphi_0+\varphi_-\varphi_1+\varphi_0\varphi_1=0
		\end{array} \right.
	\end{equation}
	From the second equation, $\varphi_-=-\f{\varphi_0\varphi_1}{\varphi_0+\varphi_1}<0$. Moreover,  
	\begin{equation}\label{2.2d}
		c = \varphi_0+\varphi_1-\f{\varphi_0\varphi_1}{\varphi_0+\varphi_1}=\f{\varphi_0^2+\varphi_1^2+\varphi_0\varphi_1}{\varphi_0+\varphi_1}>0.
	\end{equation}
	So, we finally have 
	\begin{equation}\label{2.2e}
		\varphi'^2 =(\varphi_1-\varphi)(\varphi-\varphi_0)(\varphi+\varphi_0+\varphi_1-c).
	\end{equation}
	To obtain an explicit formula for the wave $\vp$, we use the substitution $\varphi=\varphi_0+(\varphi_1-\varphi_0)z^2$. With it, we get  
	$$
	z'^2=\alpha^2(1-z^2)(1-\kappa^2+\kappa^2z^2),
	$$ 
	where
	\begin{equation}\label{2.2f}
		\kappa^2=\frac{\varphi_1-\varphi_0}{2\varphi_1+\varphi_0-c}, \; \; \alpha^2=\frac{2\varphi_1+\varphi_0-c}{4}
	\end{equation}
	The solution for $z(x)$ is $z(x) = cn(\alpha x, \kappa)$, which yields the expression for $\varphi$:
	\begin{equation}\label{2.2g}
		\varphi(x)=\varphi_0+(\varphi_1-\varphi_0)cn^2(\alpha x, \kappa).
	\end{equation}
	Since the fundamental period of $cn^2(x)$ is $2K(\kappa)$, it follows that the fundamental period of $\varphi$ is
	$$2T=\frac{2K(\kappa)}{\alpha}=\frac{4K(\kappa)}{\sqrt{2\varphi_1+\varphi_0-c}}.
	$$ 
	 We now state the main result in this section. 
	 \begin{theorem}
	 	\label{theo:10} 
	 	Let $T>0$ and $\kappa\in (0,1)$, and let $\vp$ be the positive $2T$-periodic wave \eqref{2.2g}, with $\alpha=\f{K(\kappa)}{T}$ and wave speed $c$ given by \eqref{2.2d}. Then, the semi-simple wave $(\vp(x-ct), 0)$ is a spectrally stable solution of \eqref{1.1}. That is, the eigenvalue problem \eqref{4.2} below does not have non-trivial solutions $(\la, \vec{U}): \Re\la>0$. 
	 \end{theorem}
	 \noindent {\bf Remark:} The proof, given in Section \ref{sec:4}, reduces the spectral stability to the Vakhitov-Kolokolov type condition $\dpr{\cl^{-1}\vp}{\vp}<0$, which in turn is equivalent to the positivity of an explicit function $\cg(\kappa)$, given in terms of elliptic integrals, see \eqref{282} below. We verify the latter graphically (see Figure \ref{fig:10}). 
	
	\subsection{The case $b\neq 0$ - three parameter family of normalized waves}
	This case requires a much more sophisticated construction, and it contains the main result of this paper. 
	\begin{theorem}
		\label{theo:20} 
		Let $a\in \rone$, $b\neq 0$, $T>0$ and $\la>0$. Then, the variational problem \eqref{40} has a minimizer $\Phi=(\vp, \psi)\in X$, with $I[\Phi]=\la$. Moreover, there are wave speeds $c=c(\la,a,b,T)$ and constants $M, N$, so that the following properties hold.
		\begin{itemize}
			\item $\vp, \psi\in C^\infty[0,2T]$, $\int_0^{2T} \vp dx=\int_0^{2T}\psi dx=0$, and neither $\vp$, nor $\psi$ vanishes identically. 
			\item $(\vp, \psi, c)$ satisfies the profile system \eqref{2.4}, so that $(a+\vp(x-ct), b+\psi(x-ct))$ is a $2T$-periodic traveling wave solution of \eqref{1.1}. 
			\item $c-a-\vp(x)>0$ for all $x\in[0,2T]$, whence 
			$$
			\psi=\f{N-b\vp}{a-c+\vp}.
			$$ 
			\item The wave is spectrally stable, i.e. the eigenvalue problem \eqref{20} below does not have non-trivial solutions $(\la, \vec{U}): \Re\la>0$. 
		\end{itemize}
	\end{theorem}

\subsection{The linearized problem and spectral stability of the waves}
	We start with a description of the linearized problem for the semi-simple waves. 
	\subsubsection{The linearized problem for semi-simple waves}

	Consider the perturbations in the form $u(t,x)=\varphi(x-ct)+p(t,x-ct)$ and $v(t,x)=q(t,x-ct)$. Plugging in the system (\ref{1.1}) and ignoring all quadratic terms, we get the following linear equation for $(p,q)$
	\begin{equation}\label{4.1}
		\left\{ \begin{array}{ll}
			p_t=-p_{xxx}+cp_x-(3\varphi p)_x\\
			\\
			q_t=((c-\varphi)q)_x.
		\end{array} \right.
	\end{equation}
	We can rewrite the equation (\ref{4.1}) in the form
	\begin{equation}
		\label{4.21}
		\vec{U}_t=\p_x \ch\vec{U},
	\end{equation}
	where
	\begin{equation}\label{4.3}
		\vec{U}=\left( \begin{array}{cc} p\\q\end{array} \right),   \; \; \; \ch=\begin{pmatrix} \mathcal{L} & 0\\ 0& c-\varphi  \end{pmatrix}, \ \ \mathcal{L}= -\partial_x^2+c-3\varphi.
	\end{equation}
	Note that a differentiation in the profile equation \eqref{2.2} leads to $\cl[\vp']=0$, whence 
	\begin{equation}
		\label{260} 
		\ch\left( \begin{array}{c} \vp'\\0\end{array} \right)=0.
	\end{equation}
Passing to the eigenvalue formulation $\vec{U}\to e^{\la t} \vec{U}$ and taking into account that $\p_x$ kills the constants, we can apply 
	$$
	\cp_0: L^2[0,2T]\to L^2_0[0,2T], \ \ \cp_0 f(x)=f(x)-\f{1}{2T}\int_0^{2T} f(y) dy,
	$$
	on both sides of $\ch$. 
	Eventually, we arrive at the standard form 
	\begin{equation}
		\label{4.2}
	\p_x \ch_0\vec{U}=\la \vec{U}, \ \ \ch_0=\cp_0 \ch \cp_0
	\end{equation}
	Denote $\cm f=(c-\varphi)f$. Since $\ch$ is a diagonal operator, $\si(\ch)=\si(\cl)\cup \si(\cm)$. From (\ref{2.2d}), we have 
	$$
	c-\varphi\geq c-\varphi_1=\frac{\varphi_0^2}{\varphi_0+\varphi_1}>0, 
	$$
	and since $\cm$ is the operator of multiplication by $c-\varphi$, $\si(\cm)=\si_{ess}(\cm)\subset [c-\varphi_1,c-\varphi_0]$.
	
	\subsubsection{The linearized problem for the normalized waves}
	Consider the perturbations in the form $u(t,x)=\varphi(x-ct)+p(t,x-ct)$ and $v(t,x)=\psi(x-ct)+q(t,x-ct)$, with $\int p(t,x) =\int q(t,x) =0$.
	
	 Plugging in the system (\ref{1.1}) and ignoring all quadratic terms, we get the following linear equation for $(p,q)$
	\begin{equation}\label{5.1}
		\left\{ \begin{array}{ll}
			p_t=\partial_x(-p_{xx}+(c-3a-3\vp) p-(b+\psi) q)\\
			\\
			q_t=\partial_x(-(b+\psi) p+(c-a-\varphi) q).
		\end{array} \right.
	\end{equation}
	We can rewrite the equation (\ref{5.1}) in the form  
	\begin{equation}\label{5.2}
		\vec{U}_t=\p_x \ch\vec{U},
	\end{equation}
	where
	\begin{equation}\label{5.3}
		\vec{U}=\left( \begin{array}{cc} p\\q\end{array} \right), \; \; \; \ch=\begin{pmatrix} L & -(b+\psi)\\ -(b+\psi) & c-a-\varphi  \end{pmatrix}, \ \ L= -\partial_x^2+(c-3a)-3\varphi.
	\end{equation}
A direct differentiation in the profile equation \eqref{2.4} yields 
\begin{equation}
	\label{115} 
	\ch \left(\begin{array}{c}
		\vp' \\ \psi'
	\end{array}\right)=0.
\end{equation}
Note again that the eigenvalue problem \eqref{5.2} is posed on the mean zero subspace $H^3_{per, 0}\times H^1_{per, 0}$. After applying the transformation $\vec{U}\to e^{\la t} \vec{U}$ and  since $\p_x$ kills the constants,   we have $\p_x \ch=\p_x\cp_0 \ch$, whence we can finally write the spectral problem in the form 
\begin{equation}
	\label{20}
\p_x \ch_0\vec{U}=\la \vec{U}, \ \ \ch_0:=\cp_0 \ch\cp_0 
\end{equation}

	{\it We  say that a pair $(\vp, \psi)$, which satisfies \eqref{2.4},  is spectrally stable}, if the eigenvalue problem \eqref{20} does not have non-trivial solutions $(\la, \vec{U}): \Re \la>0$. 
	
	
	\section{Homoclinics on the line - main results} 
	\label{sec:22}
We now turn to traveling waves of \eqref{1.1} on the whole line, which are homoclinic to a constant state $(a,b)$. That is, these are solitary waves (pulses), which propagate on the background $(a,b)$, and converge to it at $\pm\infty$. More precisely, we look for solutions 
	$$
	u(t,x)=a+\vp(x-ct), v(t,x)=b+\psi(x- ct),
	$$
	 so that $\lim_{x\to \pm \infty}\vp(x)=\lim_{x\to \pm \infty}\psi(x)=0$, for some real $a, b$. Similar to the derivation of \eqref{10}, we obtain 
\begin{equation}
	\label{d:2.3}
	\left\{ \begin{array}{ll}
		(3a-c)\varphi'+b \psi'+3\varphi\varphi'+\varphi'''+\psi\psi'=0\\
		\\
		(a-c)\psi'+b \vp'+(\varphi\psi)'=0. \end{array} \right.
\end{equation}
	which, after integration and taking into account the decay of $\vp, \psi$ at $\pm\infty$, results in 
	\begin{equation}
		\label{d:2.4}
		\left\{ \begin{array}{ll}
			(3a-c)\varphi+b \psi+\frac{3}{2}\varphi^2+\varphi''+\frac{1}{2}\psi^2=0\\
			\\
			(a-c+\vp)\psi+b \vp=0, \end{array} \right., \ \ x\in \rone 
	\end{equation}
The linearization around such waves works exactly as in the periodic case\footnote{except that there is no need to project onto mean zero functions, which is irrelevant on the whole line}. Specifically, 
 \begin{equation}
 	\label{d:5.2}
 \p_x \ch\vec{U}=\la 	\vec{U}, 
 \end{equation}
where
\begin{equation}\label{d:5.3}
	\vec{U}=\left( \begin{array}{cc} p\\q\end{array} \right), \; \; \; \ch=\begin{pmatrix} L & -(b+\psi)\\ -(b+\psi) & c-a-\varphi  \end{pmatrix}, \ \ L= -\partial_x^2+(c-3a)-3\varphi.
\end{equation}
We are ready to state the  main result in this section. 
\begin{theorem}
	\label{d:theo:20} 
	Let $a\in \rone$, $b>0$ and $\la>0$. Then, there is a solution $(\vp, \psi)$ of \eqref{d:2.4}, with $\int_{-\infty}^\infty  \vp^2+\psi^2=\la$.  Moreover, there are wave speeds $c=c(\la,a,b)$, so that the following properties hold.
	\begin{itemize}
		\item $(\vp, \psi, c)$ satisfies the profile system \eqref{d:2.4}, so that $(a+\vp(x-ct), b+\psi(x-ct))$ is a  traveling wave solution of \eqref{1.1}. In addition,   $\vp, \psi\in C^\infty(\rone)$,  and neither $\vp$, nor $\psi$ vanishes identically.  
		
		\item Both functions $\vp, \psi$ are bell-shaped,  that is positive, even and decreasing on $(0, +\infty)$. 
		\item $c>2a+\sqrt{a^2+b^2}$ and $c-a-\vp(x)>0$ for all $x\in\rone$, whence 
		$$
		\psi=b \f{\vp}{c-a-\vp}.
		$$ 
		\item The wave is spectrally stable, i.e. the eigenvalue problem \eqref{d:5.2} does not have non-trivial solutions $(\la, \vec{U}): \Re\la>0$. 
	\end{itemize}
\end{theorem}
Some remarks and discussion follows. 
\begin{itemize}
	\item For $a=0$, after the scaling $b\to 1$, the waves of Theorem \ref{d:theo:20} coincide with the solitary waves with speed $c>1$, which were constructed in \cite{LY} by phase plane methods, and for which the orbital stability is established in \cite{LY}. Theorem \ref{d:theo:20} provides, in addition, the case $a\neq 0$, together with the variational characterization of the waves. 
	\item The case $b<0$ reduces to $b>0$, due to the symmetry $(u,v)\to (u,-v)$ of \eqref{1.1}. Namely, if $(\vp,\psi)$ is a wave for the background $(a,|b|)$, then $(\vp,-\psi)$ is a wave for the background $(a,-|b|)$. 
	\item As in Theorem \ref{theo:20}, the existence, together with the relevant spectral information, is obtained through a judiciously chosen constrained minimization problem, see \eqref{d:40} in Section \ref{sec:5}. The new ingredients are the symmetric decreasing rearrangement, which takes care of the translation invariance, and an additional argument, which rules out the loss of mass at infinity.
	
\end{itemize}

	\section{Preliminaries}
\label{sec:2}
	\subsection{Local well-posedness for \eqref{1.1}}
	\label{sec:2.0}
	
	In this section, $H^k$ denotes either $H^k_{per}[0,2T]$ or $H^k(\rone)$, and $\|(u,v)\|_{H^2}^2:=\|u\|_{H^2}^2+\|v\|_{H^2}^2$, where $\|f\|_{H^2}^2=\|f\|^2+\|f''\|^2$. We use the Sobolev embedding 
	\begin{equation}
		\label{21}
		\|f'\|_{L^\infty}\leq C_S\|f\|_{H^2},
	\end{equation}
	where $C_S$ depends only on $T$ (and it is an absolute constant on $\rone$). 
	
	The following well-posedness result follows the standard approach of energy estimates. 
	\begin{proposition}
		\label{prop:5}
		Let $(u_0,v_0)\in H^2\times H^2$. Then, there is $T^*=\f{c_0}{\|(u_0,v_0)\|_{H^2}}$, where $c_0>0$ depends only on $C_S$, and a unique solution 
		$$
		(u,v)\in L^\infty([0,T^*]; H^2\times H^2)\cap C([0,T^*]; H^1\times H^1)
		$$
		of \eqref{1.1}, with $(u,v)(0)=(u_0,v_0)$. Moreover,
$$
\sup_{0\leq t\leq T^*} \|(u,v)(t)\|_{H^2}\leq 2\|(u_0,v_0)\|_{H^2}.
$$

	\end{proposition}
	\noindent {\bf Remark:} Proposition \ref{prop:5} applies both in the periodic case and on the whole line. Of course, the $H^2\times H^2$ result can be improved by more sophisticated methods. Indeed, on the whole line, it has been improved to $H^s\times H^s$, $s>\f{3}{2}$, in \cite{WLG}. The continuity of the solution map in $C([0,T^*];H^2\times H^2)$ follows by the standard Bona-Smith argument, \cite{BS}, which we do not reproduce herein. Similarly, the same proof applies in $H^s\times H^s$ for every integer $s\geq 2$.
	\begin{proof}
		The main point is the following a priori estimate. Let $(u,v)$ be a smooth solution of the regularized system 
		\begin{equation}
			\label{22}
			\begin{cases}
				u_t+u_{xxx}+3uu_x+vv_x=\mu u_{xx}, \\
				v_t+(uv)_x=\mu v_{xx},
			\end{cases}
		\end{equation}
		where $\mu\geq 0$, and let $U=u_{xx}$, $V=v_{xx}$. First, since $\int u\, uu_x dx=0$ and
$$
\int u v v_x dx+\int v(uv)_x dx=0,
$$
we have 
		$$
		\f{d}{dt}\(\|u\|^2+\|v\|^2\)=-2\mu \(\|u_x\|^2+\|v_x\|^2\)\leq 0.
		$$
		Next, differentiating \eqref{22} twice, we obtain 
		$$
		\begin{cases}
			U_t+U_{xxx}+3uU_x+9u_xU+vV_x+3v_xV=\mu U_{xx}, \\
			V_t+uV_x+3u_xV+vU_x+3v_xU=\mu V_{xx}. 
		\end{cases}
		$$
		Take dot product of the first equation with $U$ and of the second one with $V$, and add them up. The dispersive term drops out, $\dpr{uU_x}{U}=-\f{1}{2}\int u_xU^2$, $\dpr{uV_x}{V}=-\f{1}{2}\int u_xV^2$, while the top order coupling terms combine into a total derivative, 
		$$
		\dpr{vV_x}{U}+\dpr{vU_x}{V}=\int v(UV)_x dx=-\int v_x UV dx.
		$$
		All in all, we arrive at 
		\begin{eqnarray*}
			& & \f{1}{2}\f{d}{dt}\(\|U\|^2+\|V\|^2\)+\mu\(\|U_x\|^2+\|V_x\|^2\)=-\f{15}{2}\int u_xU^2 dx-\f{5}{2}\int u_xV^2 dx-5\int v_xUV dx\leq \\
			&\leq & C\(\|u_x\|_{L^\infty}+\|v_x\|_{L^\infty}\)\(\|U\|^2+\|V\|^2\).
		\end{eqnarray*}
		Thus, by \eqref{21}, $E(t):=\|(u,v)(t)\|_{H^2}^2$ satisfies $E'(t)\leq C_1 E^{\f{3}{2}}(t)$. Integrating this differential inequality, we obtain 
		\begin{equation}
			\label{23}
			E(t)\leq C_2 E(0), \ \ 0\leq t\leq T^*:=\f{1}{C_1\sqrt{E(0)}}. 
		\end{equation}
		Note that \eqref{23} is uniform in $\mu\geq 0$. 
		
		We now show the  existence. For fixed $\mu>0$, \eqref{22} is a semilinear parabolic system, with nonlinearity in divergence form $\p_x(\f{3}{2}u^2+\f{1}{2}v^2, uv)$. Since $H^2$ is an algebra, and the multiplier of $\p_x e^{t(\mu\p_x^2-\p_x^3)}$ is bounded by $|\xi|e^{-\mu t\xi^2}\leq C(\mu t)^{-\f{1}{2}}$, a standard contraction argument for the Duhamel formulation provides a unique local solution
$$
(u^\mu, v^\mu)\in C([0,\tau_\mu];H^2\times H^2),
$$
which is smooth for $t>0$, and which can be continued as long as its $H^2$ norm remains bounded. Hence, the computations above are justified, and by \eqref{23}, $\tau_\mu\geq T^*$ and 
		$$
		\sup_{t\leq T^*}\|(u^\mu,v^\mu)(t)\|_{H^2}\leq 2\|(u_0,v_0)\|_{H^2},
		$$
		 for all $\mu\in (0,1]$. From \eqref{22}, $\p_t u^\mu, \p_t v^\mu$ are bounded in $L^\infty([0,T^*]; H^{-1})$, uniformly in $\mu$. By the Arzel\`a-Ascoli theorem and the compactness of the embedding $H^2\hookrightarrow H^1$ (on bounded intervals, in the case of $\rone$), after passing to a subsequence $\mu_j\to 0$, we have $(u^{\mu_j}, v^{\mu_j})\to (u,v)$ in $C([0,T^*]; H^1\times H^1)$ (in $C([0,T^*]; H^1_{loc}\times H^1_{loc})$ on $\rone$), and weak$*$ in the space $L^\infty([0,T^*];H^2\times H^2)$. This is enough to pass to the limit in the nonlinear terms, and so $(u,v)$ is a solution of \eqref{1.1}, with the stated properties. 
		
		We now turn to  uniqueness. Let $(u_1,v_1), (u_2, v_2)$ be two solutions in the class above, with the same initial data, and let $w=u_1-u_2$, $z=v_1-v_2$, $\si=u_1+u_2$, $\rho=\f{1}{2}(v_1+v_2)$. Then,
		$$
		\begin{cases}
			w_t+w_{xxx}+\f{3}{2}(\si w)_x+(\rho z)_x=0, \\
			z_t+(u_1z)_x+(v_2w)_x=0. 
		\end{cases}
		$$
		Take dot product with $w$ and $z$ respectively (the pairings are between $H^{-1}$ and $H^1$). We have $\dpr{(\si w)_x}{w}=\f{1}{2}\int \si_x w^2$, $\dpr{(u_1z)_x}{z}=\f{1}{2}\int u_{1,x}z^2$, while, writing $v_2=\rho-\f{1}{2}z$, 
		\begin{eqnarray*}
			 \dpr{(\rho z)_x}{w}+\dpr{(v_2w)_x}{z} &=& \int \rho_x zw dx+\int \rho\, (z_xw+w_xz) dx+\int v_{2,x}wz dx-\f{1}{2}\int z^2 w_x dx= \\
			&=& \int v_{2,x}wz dx-\f{1}{2}\int z^2w_x dx.
		\end{eqnarray*}
		It follows that 
		$$
		\f{d}{dt}\(\|w\|^2+\|z\|^2\)\leq C\(\|\si_x\|_{L^\infty}+\|u_{1,x}\|_{L^\infty}+\|v_{2,x}\|_{L^\infty}+\|w_x\|_{L^\infty}\)\(\|w\|^2+\|z\|^2\)\leq C'\(\|w\|^2+\|z\|^2\),
		$$
		by \eqref{21} and the $L^\infty H^2$ bounds of the two solutions. Now, Gronwall's inequality implies $w=z=0$. 
	\end{proof}

	\subsection{Stability of KdV-like eigenvalue problems}
	An ingredient, which is needed in the proof of the stability, is the following criterion for KdV-like eigenvalue problems, recently established in \cite{HHS1}. 
	\begin{proposition}[Corollary 1, \cite{HHS1}]
		\label{cor:10} 
		Assume that a self-adjoint operator $\cq, D(\cq)\subset L^2(\rone)$ enjoys the properties 
		\begin{itemize}
			\item $\cq=\cq^*$, and it maps real-valued into real-valued functions, 
			\item $\cq[\eta']=0$ for some smooth {\it real-valued} (vector) function $\eta$,
			\item  $\cq|_{\{\eta\}^\perp}\geq 0$.
		\end{itemize}
		Then,  the eigenvalue problem $\p_x \cq z=\la z$ is spectrally stable. 
	\end{proposition}
	Note that our problem \eqref{5.3} is not quite in this form, as it is posed in the periodic space $L^2_0[0,2T]$. However, the proof of Corollary 1, in \cite{HHS1},  goes through verbatim, and we have the following version herein. 
	\begin{proposition}
		\label{cor:101} 
		Assume that a self-adjoint operator $\cq, D(\cq)\subset L^2_0[0,2T]$ enjoys the properties 
		\begin{itemize}
			\item $\cq=\cq^*$, and it maps real-valued into real-valued functions, 
			\item $\cq[\eta']=0$ for some smooth {\it real-valued} function $\eta$,
			\item  $\cq|_{\{\eta\}^\perp}\geq 0$.
		\end{itemize}
		Then,  the eigenvalue problem $\p_x \cq z=\la z$ is spectrally stable. 
	\end{proposition}

\subsection{Positivity on a codimension one subspace}
\label{sec:2.2}

	Let $\cs$ be a self-adjoint operator on a Hilbert space, which is bounded from below. We denote by $n(\cs)$ its Morse index, that is the number of negative eigenvalues of $\cs$, counted with multiplicities, and $z(\cs)$ is the dimension of $Ker[\cs]$. For a closed subspace $Y$, $n(\cs|_Y)$ is the maximal dimension of a subspace of $Y\cap D(\cs)$, on which the quadratic form $\dpr{\cs u}{u}$ is negative definite. Accordingly, $\cs|_Y\geq 0$ means $\dpr{\cs u}{u}\geq 0$ for all $u\in Y\cap D(\cs)$. For a symmetric matrix $\cd$, $n(\cd)$ and $z(\cd)$ are the number of its negative and zero eigenvalues respectively. 
	
	The following result is well-known, see for example \cite{GSS, Pel, CPV} and \cite{Kap}. 
	\begin{lemma}
		\label{le:20}
		Let $\cs=\cs^*$ be such that $\si(\cs)\cap(-\infty,\de)$ consists of finitely many eigenvalues of finite multiplicity, for some $\de>0$. Let $v_1,\ldots, v_M\in Ker[\cs]^\perp$ be linearly independent, and let $\cd$ be the symmetric matrix $\cd_{kl}:=\dpr{\cs^{-1}v_k}{v_l}$, $1\leq k,l\leq M$. Then, 
		\begin{equation}
			\label{60}
			n\(\cs|_{\{v_1,\ldots, v_M\}^\perp}\)=n(\cs)-n(\cd)-z(\cd).
		\end{equation}
	\end{lemma}
	Note that $\cs^{-1}$ is well-defined on $Ker[\cs]^\perp$, as $0$ is either in the resolvent set of $\cs$, or it is an isolated eigenvalue of finite multiplicity. We will mostly need the co-dimension one case. As $n(\dpr{\cs^{-1}v}{v})+z(\dpr{\cs^{-1}v}{v})=1$ exactly when $\dpr{\cs^{-1}v}{v}\leq 0$, \eqref{60} yields the following. 
	\begin{corollary}
		\label{cor:20}
		Let $\cs$ be as in Lemma \ref{le:20}, with $n(\cs)=1$, and let $0\neq v\in Ker[\cs]^\perp$. Then, $\cs|_{\{v\}^\perp}\geq 0$ \underline{if and only if} $\dpr{\cs^{-1}v}{v}\leq 0$. 
	\end{corollary}

	\section{Normalized periodic waves - existence and stability} 
	\label{sec:3}
	We start with the existence of the periodic waves. 
	Throughout this section, all functions are $2T$-periodic, all integrals are over $[0,2T]$, and $\|\cdot\|$ denotes the norm of $L^2[0,2T]$. We denote by $H^1_0$ and $L^2_0$ the mean-zero subspaces of $H^1_{per}[0,2T]$ and $L^2[0,2T]$ respectively, and we set 
	$$
	X:=H^1_0\times L^2_0, \ \ \|(h,k)\|_X:=\|h'\|+\|k\|.
	$$
	Consider the constrained minimization problem
	\begin{equation}
		\label{40}
		\begin{cases}
			J[u,v]:=\int \((u')^2-u^3- u v^2 - 2b u v - 3a u^2-a v^2\) dx\to \min \\
			I[u,v]:=\int (u^2+v^2) dx=\la, \ \ (u,v)\in X.
		\end{cases}
	\end{equation}
	It is worth pointing out that $\f{1}{2}J$ is nothing but the Hamiltonian $\int \(\f{1}{2} u_x^2-\f{1}{2}u^3-\f{1}{2} u v^2\) dx$ of \eqref{1.1}, evaluated at $(a+u, b+v)$, after discarding the constants and the terms which are linear in $u,v$ (the latter vanish on $X$). In particular, the terms $-2buv$ and $-av^2$ in \eqref{40} are exactly the ones which produce the profile system \eqref{2.4} and the operator $\ch$ in \eqref{5.3}. 
	Introduce 
	$$
	m(\la)=\inf\limits_{I[u,v]=\la} J[u,v]
	$$
	We show first that $m(\la)$ is indeed bounded from below for each $\la>0$. 
	By Sobolev embedding, 
	\begin{equation}
		\label{45}
		\|u\|_{L^\infty}\leq C \|u'\|, \ \ u\in H^1_0.
	\end{equation}
	In particular, $J$ is a polynomial of degree three in $(u,v)$, with coefficients, which are bounded multilinear forms on $X$, so $J\in C^\infty(X)$. Moreover, if $I[u,v]=\la$, then by \eqref{45}, 
	\begin{eqnarray*}
		& & |\int u^3|+|\int uv^2|\leq 2\la \|u\|_{L^\infty}\leq C \la \|u'\|, \\
		& &  |\int (2buv+3au^2+av^2)|\leq (|b|+3|a|)\la.
	\end{eqnarray*}
	whence 
	\begin{equation}
		\label{47}
		J[u,v]\geq \|u'\|^2-C \la. 
	\end{equation}
	So, $m(\la)>-\infty$ for every $\la>0$, and every minimizing sequence is bounded in $X$. 
	
	However, it is hard to construct the solutions to \eqref{40} directly, as there is no compactness in the $v$ variable (i.e. no additional smoothness is available). To fix this, we consider a sequence of approximate problems, and then we take a limit. 
	\subsection{Approximate variational problem}
	Let $X_1:=H^1_0\times H^1_0$ and for $0<\eps\leq 1$, consider instead 
	\begin{equation}
		\label{80}
		\begin{cases}
			J_\eps[u,v]:= \int \(\eps (v')^2 +(u')^2-u^3- u v^2 - 2b u v - 3a u^2-a v^2\) dx\to \min \\
			I[u,v]=\la, \ \ (u,v)\in X_1,
		\end{cases}
	\end{equation}
	Define 
	$$
	m_\eps(\la)=\inf\limits_{I[u,v]=\la} J_\eps[u,v]
	$$
	Next, we collect the properties of the regularized problem \eqref{80}.
	\begin{proposition}
		\label{le:40}
		Let $a,b\in \rone$, $T>0$, $\la>0$. Then, 
		\begin{itemize}
			\item For every $0<\eps\leq 1$, \eqref{80} has a minimizer $\Phi_\eps=(\vp_\eps, \psi_\eps)\in X_1$.
			
			\item There is $C$, independent of $\eps\in (0,1]$, so that 
			\begin{equation}
				\label{3cl}
				\|\vp_\eps'\|+\eps\|\psi_\eps'\|^2+|c_\eps|\leq C.
			\end{equation}
			\item There is $c=c_\eps\in \rone$, so that 
			\begin{equation}
				\label{84}
				\left\{ \begin{array}{ll}
					(3a-c)\varphi_\eps+b \psi_\eps+\frac{3}{2}\varphi_\eps^2+\varphi_\eps''+\frac{1}{2}\psi_\eps^2=M\\
					\\
					\eps\psi_\eps''+(a-c+\vp_\eps)\psi_\eps+b \vp_\eps=N, \end{array} \right., \ \ x\in [0,2T]
			\end{equation}
			\item The linearized operator 
			$$
			\ch_\eps=\begin{pmatrix} -\partial_x^2+(c-3a)-3\varphi_\eps & -(b+\psi_\eps)\\ -(b+\psi_\eps) & -\eps\p_x^2+ c-a-\varphi_\eps \end{pmatrix}, 
			$$
			satisfies $\ch_\eps|_{\{\Phi_\eps\}^\perp}\geq 0$. More precisely,  for all $\eta\in X_1: \dpr{\eta}{\Phi_\eps}=0$,
			\begin{equation}
				\label{845}
				\dpr{\ch_\eps \eta}{\eta}\geq 0.
			\end{equation}
			\item $\lim_{\eps\to 0+} m_\eps(\la)=m(\la)$. 
		\end{itemize}
	\end{proposition}
	\begin{proof}
		Since $J_\eps[u,v]\geq J[u,v]$ on $X_1\subset X$, and $m(\la)$ is bounded from below, so is $m_\eps(\la)$. Since $J_\eps\geq J$, \eqref{47} yields
		\begin{equation}
			\label{85}
			J_\eps[u,v]\geq \f{1}{2}\|u'\|^2+\eps\|v'\|^2-C_0, \ \ (u,v)\in X_1, \ \ I[u,v]=\la.
		\end{equation}
		Let $(u_n,v_n)$ be a minimizing sequence for \eqref{80}. By \eqref{85}, it is bounded in $X_1$, so after eventually passing to a subsequence, $(u_n,v_n)\rightharpoonup (u,v)$ weakly in $H^1\times H^1$ and, by the compact embedding $H^1_{per}\hookrightarrow C$, uniformly. Then, $(u,v)\in X_1$, $I[u,v]=\la$, all the terms of $J_\eps$ other than $\|u'\|^2+\eps\|v'\|^2$ converge, and
$$
\|u'\|^2+\eps\|v'\|^2\leq \liminf (\|u_n'\|^2+\eps\|v_n'\|^2).
$$
So, $(u,v)$ is a minimizer. 
		
		Since $J_\eps\leq J_1$ on $X_1$, we have $m_\eps(\la)\leq m_1(\la)$. Thus, by \eqref{85}, 
		$$
		\f{1}{2}\|\vp_\eps'\|^2+\eps\|\psi_\eps'\|^2\leq m_1(\la)+C_0.
		$$ 
		Next, take dot product with $\vp_\eps$ ($ \psi_\eps$ respectively) in \eqref{84}, and add them up.  We obtain  
		$$
		-2c_\eps \la=2\eps\|\psi_\eps'\|^2+2\|\vp_\eps'\|^2-3\int \vp_\eps^3-3\int \vp_\eps\psi_\eps^2-4b\int \vp_\eps\psi_\eps-6a\|\vp_\eps\|^2-2a\|\psi_\eps\|^2,
		$$
		and by \eqref{45}, the right-hand side is bounded by $C(1+\|\vp_\eps'\|^2+\eps\|\psi_\eps'\|^2)^2$. This shows  \eqref{3cl}.

		We now prove \eqref{84} and \eqref{845}. Recall that $\|\Phi_\eps\|^2=I[\Phi_\eps]=\la$. Fix $\eta=(h,k)\in X_1$, $\eta\neq 0$, with $\dpr{\eta}{\Phi_\eps}=0$. Then,
		$$
		\|\Phi_\eps+\de\eta\|^2=\la+\de^2\|\eta\|^2,
		$$
		whence for all $\de\in\rone$,
		$$
		\Phi_\eps(\de):=\theta(\de)(\Phi_\eps+\de\eta)\in X_1, \ \ I[\Phi_\eps(\de)]=\la, \ \ \theta(\de):=\f{\sqrt{\la}}{\sqrt{\la+\de^2\|\eta\|^2}}.
		$$
		Introduce
		$$
		f(\de):=J_\eps[\Phi_\eps(\de)].
		$$
		Since $\Phi_\eps$ is a minimizer of \eqref{80}, $f$ has a minimum at $\de=0$. Write $J_\eps=P_\eps+K$, where
		$$
		P_\eps[u,v]:=\int \((u')^2+\eps(v')^2-2buv-3au^2-av^2\) dx, \ \ K[u,v]:=-\int (u^3+uv^2) dx
		$$
		are the quadratic and the cubic parts of $J_\eps$. Then,
		$$
		f(\de)=\theta^2(\de) P_\eps[\Phi_\eps+\de\eta]+\theta^3(\de) K[\Phi_\eps+\de\eta]
		$$
		is a smooth function of $\de$, as $\de\to P_\eps[\Phi_\eps+\de\eta]$ and $\de\to K[\Phi_\eps+\de\eta]$ are polynomials. Since 
		$$
		\theta(\de)=1-\f{\de^2\|\eta\|^2}{2\la}+O(\de^4),
		$$
		 we have
		$$
		\Phi_\eps(\de)=\Phi_\eps+\de\eta-\f{\de^2\|\eta\|^2}{2\la}\Phi_\eps+O(\de^3)
		$$
		in $X_1$. Plugging this in the (exact) Taylor expansion of the cubic polynomial $J_\eps$ around $\Phi_\eps$,
		$$
		J_\eps[\Phi_\eps+w]=J_\eps[\Phi_\eps]+J_\eps'(\Phi_\eps)w+\f{1}{2}J_\eps''(\Phi_\eps)[w,w]+K[w],
		$$
		we obtain
		$$
		f(\de)=f(0)+A\de+B\de^2+O(\de^3),
		$$
		where
		$$
		A:=J_\eps'(\Phi_\eps)\eta, \ \ B:=\f{1}{2}J_\eps''(\Phi_\eps)[\eta,\eta]-\f{\|\eta\|^2}{2\la}J_\eps'(\Phi_\eps)\Phi_\eps.
		$$
		By direct computation,
		\begin{eqnarray*}
			J_\eps'(\Phi_\eps)\eta &=& 2\int \(\vp_\eps' h'+\eps\psi_\eps' k'\) dx-\int \(3\vp_\eps^2+\psi_\eps^2+2b\psi_\eps+6a\vp_\eps\)h dx-\\
			&-& 2\int \(\vp_\eps\psi_\eps+b\vp_\eps+a\psi_\eps\)k dx, \\
			\f{1}{2}J_\eps''(\Phi_\eps)[\eta,\eta] &=& \int \((h')^2+\eps (k')^2-3(\vp_\eps+a)h^2-2(b+\psi_\eps)hk-(\vp_\eps+a)k^2\) dx.
		\end{eqnarray*}
		Since $f$ has a minimum at zero,
		$$
		A=f'(0)=0, \ \ B=\f{1}{2}f''(0)\geq 0.
		$$
		
		We first show \eqref{84}. We have shown that $J_\eps'(\Phi_\eps)\eta=0$ for all $\eta\in X_1: \eta\perp\Phi_\eps$. For an arbitrary $\eta\in X_1$, the function
		$$
		\eta-\f{\dpr{\eta}{\Phi_\eps}}{\la}\Phi_\eps\in X_1
		$$
		is orthogonal to $\Phi_\eps$, whence
		\begin{equation}
			\label{86}
			J_\eps'(\Phi_\eps)\eta+2c_\eps\dpr{\Phi_\eps}{\eta}=0, \ \ \eta\in X_1, \ \ \ c_\eps:=-\f{J_\eps'(\Phi_\eps)\Phi_\eps}{2\la}.
		\end{equation}
		Take $\eta=(h,0)$ in \eqref{86}. We obtain
		$$
		\int \vp_\eps' h' dx=\int G_\eps h dx, \ \ h\in H^1_0,
		$$
		where
		$$
		G_\eps:=\f{3}{2}\vp_\eps^2+\f{1}{2}\psi_\eps^2+b\psi_\eps+(3a-c_\eps)\vp_\eps\in C[0,2T].
		$$
		For an arbitrary $g\in C^\infty_{per}[0,2T]$, the function $h=g-\f{1}{2T}\int g$ belongs to $H^1_0$, whence the distribution $\vp_\eps''+G_\eps$ annihilates all mean zero test functions. Thus, it is a constant, that is $\vp_\eps''+G_\eps=M_\eps$, which is exactly the first equation in \eqref{84}, with
		$$
		M_\eps=\f{1}{2T}\int G_\eps dx=\f{1}{2T}\int \(\f{3}{2}\vp_\eps^2+\f{1}{2}\psi_\eps^2\) dx.
		$$
		Similarly, $\eta=(0,k)$ in \eqref{86} yields
		$$
		\eps\int \psi_\eps' k' dx=\int \((a-c_\eps+\vp_\eps)\psi_\eps+b\vp_\eps\)k dx, \ \ k\in H^1_0,
		$$
		whence
		$$
		\eps\psi_\eps''+(a-c_\eps+\vp_\eps)\psi_\eps+b\vp_\eps=N_\eps, \ \ N_\eps=\f{1}{2T}\int \vp_\eps\psi_\eps dx,
		$$
		which is the second equation in \eqref{84}. From these equations, $\vp_\eps'', \psi_\eps''\in C[0,2T]$, and bootstrapping yields $\vp_\eps, \psi_\eps\in C^\infty$. Note also that the constraint $I[\Phi_\eps]=\la$ implies that
		$$
		|M_\eps|\leq \f{3\la}{4T}, \ \ |N_\eps|\leq \f{\la}{4T},
		$$
		uniformly in $\eps\in (0,1]$.
		
		Next, we show \eqref{845}. Taking $\eta=\Phi_\eps$ in \eqref{86} gives
		$$
		J_\eps'(\Phi_\eps)\Phi_\eps=-2c_\eps\la,
		$$
		whence
		\begin{eqnarray*}
			B &=& \f{1}{2}J_\eps''(\Phi_\eps)[\eta,\eta]+c_\eps\|\eta\|^2= \\
			&=& \int \((h')^2+(c_\eps-3a-3\vp_\eps)h^2-2(b+\psi_\eps)hk+\eps (k')^2+(c_\eps-a-\vp_\eps)k^2\) dx=\dpr{\ch_\eps\eta}{\eta},
		\end{eqnarray*}
		where $\dpr{\ch_\eps\eta}{\eta}$ is understood in the sense of quadratic forms, for $\eta\in X_1$. Thus, \eqref{845} holds, since $\dpr{\ch_\eps\eta}{\eta}=B\geq 0$.

		Finally, for the last claim, we have that $J_\eps[u,v]\geq J[u,v]$, so taking $\inf_{I[u,v]=\la}$ and then \\ $\liminf_{\eps\to 0+}$ implies  $\liminf_{\eps\to 0+} m_\eps(\la)\geq m(\la)$. 
		
		Conversely, fix $\de>0$ and select $(u_\de, v_\de)\in X_1$ so that $J[u_\de, v_\de]<m(\la)+\de, I[u_\de, v_\de]=\la$. On the other hand 
		$
		m_\eps(\la)\leq J_\eps(u_\de, v_\de), 
		$
		whence 
		$$
		\limsup_{\eps\to 0+} m_\eps(\la)\leq \limsup_{\eps\to 0+} J_\eps(u_\de, v_\de)=J[u_\de, v_\de]<m(\la)+\de. 
		$$
		As $\de>0$ is arbitrary, we conclude that the limit exists and $\lim_{\eps\to 0+} m_\eps(\la)=m(\la)$.

	\end{proof}
	We now take the limit as $\eps\to 0$. 
	\subsection{Limit as $\eps\to 0+$}
	By Proposition \ref{le:40}, after eventually passing to a subsequence, $c_\eps\to c$ and $\vp_\eps\rightharpoonup \vp$ weakly in $H^1[0,2T]$, $\psi_\eps\rightharpoonup \psi$ weakly in $L^2[0,2T]$.  Note that by the compactness of the embedding $H^1_0[0,2T]$ into $L^2_0[0,2T]$, we can select a strongly convergent subsequence, so that $\lim_n \|\vp_{\eps_n}-\vp\|_{L^2}=0$. 
	
	Since $\psi_{\eps_n}\rightharpoonup \psi$ weakly in $L^2$, we have that for every positive continuous function $\chi$, 
	$\psi_{\eps_n}\sqrt{\chi} \rightharpoonup \psi\sqrt{\chi}$ also weakly in $L^2$. 
	By the lower semi-continuity of the norm, with respect to weak convergence 
	\begin{equation}
		\label{951} 
	\int_0^{2T} \chi \psi^2 dx \leq  \liminf_n \int_0^{2T} \chi \psi_{\eps_n}^2 dx 
\end{equation}
	
	In addition, $\{\psi_\eps^2\}$ is bounded in $L^1[0,2T]\subset M[0,2T]=C[0,2T]^*$, the space of signed Borel measures. As bounded sets in $M[0,2T]$ are weak$*$ sequentially compact,  the sequence $\psi_\eps^2$ has a weak$*$  convergent subsequence, say $\eps_n\to 0+$. So, we have that for some measure $\si\in M[0,2T]$, 
	\begin{equation}
		\label{95} 
		\psi_{\eps_n}^2 dx\rightharpoondown \psi^2dx+\si. 
	\end{equation}
	It follows from \eqref{95} and \eqref{951} that $\si\in M[0,2T]$ is a non-negative measure, given by
	$$
	\dpr{\chi}{\si}:=\lim_n \int \chi(x)(\psi_{\eps_n}^2(x)-\psi^2(x)) dx.
	$$
	Importantly, we can upgrade the weak convergence $\psi_{\eps_n}\rightharpoonup \psi$ to a strong convergence in $L^2[0,2T]$ (which is our goal), if and only if $\si=0$.
	Indeed, testing \eqref{95} with $\chi\equiv 1$ gives 
	$$
	\lim_n \|\psi_{\eps_n}\|^2=\|\psi\|^2+\si([0,2T]).
	$$
	 Since $\si\geq 0$, we have that $\si=0$ if and only if $\lim_n \|\psi_{\eps_n}\|=\|\psi\|$, which together with $\psi_{\eps_n}\rightharpoonup \psi$ is equivalent\footnote{This is an instance of the well-known Kadec property of Hilbert spaces. Namely, if a sequence of vectors converges weakly $x_n\rightharpoonup x$, then $\lim_n \|x_n\|=\|x\|$ is equivalent to $\lim_n \|x_n-x\|=0$. This extends to Banach spaces with uniformly convex norms, in particular to $L^p$, $1<p<\infty$. } to $\lim_n \|\psi_{\eps_n}-\psi\|=0$.
	
	\begin{proposition}
		\label{prop:18} 
		Let $b\neq 0$, $a\in \rone$, $T>0$, $\la>0$, and let $\eps_j\to 0+$. Then, there is a subsequence (not re-labeled) and $\Phi=(\vp,\psi)\in X$, $c\in \rone$, so that 
		$$
		\vp_{\eps_j}\to \vp \ \ \textup{in} \ \ H^1, \ \ \ \psi_{\eps_j}\to \psi \ \ \textup{in} \ \ L^2, \ \ \ \eps_j\|\psi_{\eps_j}'\|^2\to 0, \ \ \ c_{\eps_j}\to c. 
		$$
		In particular, $(\vp, \psi)$ is a constrained minimizer of \eqref{40} and $m(\la)$ is attained. Moreover,
		\begin{equation}
			\label{110} 
			c-a-\vp(x)>0, \ \ x\in [0,2T].
		\end{equation}
	\end{proposition}
	\begin{proof}
		By Proposition \ref{le:40}, the bounds on $M_\eps, N_\eps$, and the weak$*$ compactness argument presented before \eqref{95}, we may and do select a subsequence, denoted by $\eps_n$, along which $c_{\eps_n}\to c$, $M_{\eps_n}\to M$, $N_{\eps_n}\to N$, $\vp_{\eps_n}\rightharpoonup \vp$ weakly in $H^1$ and strongly in $L^2$, $\psi_{\eps_n}\rightharpoonup \psi$ weakly in $L^2$, and \eqref{95} holds. 
		
		We start with the derivation of the limiting Euler-Lagrange equations.
		We pass to the limit in \eqref{84} in the sense of distributions. First, $\eps_n\psi_{\eps_n}''\to 0$ in $\cd'$, since
$$
\dpr{\eps_n\psi_{\eps_n}''}{g}=\eps_n\dpr{\psi_{\eps_n}}{g''}
$$
and $\|\psi_{\eps_n}\|\leq \sqrt{\la}$. Also, $\vp_{\eps_n}^2\to \vp^2$ in $L^1$ and\footnote{strong times weak convergence produces weak convergence} $\vp_{\eps_n}\psi_{\eps_n}\rightharpoonup \vp\psi$. 
		
		 The only term in \eqref{84} which does not converge to its counterpart is $\psi_{\eps_n}^2$, which converges to $\psi^2 dx+\si$, by \eqref{95}. We conclude that
		\begin{equation}
			\label{88}
			\begin{cases}
				\vp''+(3a-c)\vp+\f{3}{2}\vp^2+b\psi+\f{1}{2}\psi^2+\f{1}{2}\si=M \ \ \textup{in} \ \ \cd', \\
				(a-c+\vp)\psi+b\vp=N \ \ \textup{a.e.}
			\end{cases}
		\end{equation}
		In particular, $\vp''$ is a finite measure, whence $\|\vp'\|_{BV[0,2T]}=\|\vp''\|_{M[0,2T]}$.
		In addition, since 
		$$
		\|\vp'\|_{L^\infty}\leq \left(\f{1}{2T} \int_0^{2T} (\vp'(x))^2dx \right)^{\f{1}{2}}+ \|\vp'\|_{BV}
		$$
		it follows that $\vp$ is Lipschitz, $|\vp(x)-\vp(y)|\leq L|x-y|$. 
		
		Our next observation is that there is $\ka>0$, so that $\liminf_{\eps\to 0+} \|\psi_\eps\|_{L^2}\geq \ka>0$. Indeed, otherwise, $\lim_n \|\psi_{\eps_n}\|_{L^2}=0$ and we have a strong limit  $\psi=0$. However, in such a scenario,  the second equation in \eqref{88} reads $b \vp=N$. As $b\neq 0$, we get $\vp=N/b=const.$, and since $\int \vp=0$, we would have $\vp=0$ as well. However, $\vp$ is a strong $L^2$ limit of $\vp_{\eps_n}$ and also $\psi=0$ is a strong limit of $\psi_{\eps_n}: \lim_n \|\psi_{\eps_n}\|_{L^2}=0$, while 
		$$
		0=\lim_n (\|\vp_{\eps_n}\|^2+\|\psi_{\eps_n}\|^2)=\lim_n I[\vp_{\eps_n}, \psi_{\eps_n}]=\la, 
		$$
		a contradiction. 
		
		Next, recall that as $\lim_n \|\vp_{\eps_n}-\vp\|_{L^2}=0$, we also have uniform convergence, $\vp_{\eps_n} \rightrightarrows \vp$. Indeed, 
		$$
		\|\vp_{\eps_n}-\vp\|_{L^\infty}^2\leq 2 \|\vp_{\eps_n}-\vp\|_{L^2} \|\vp'_{\eps_n}-\vp'\|_{L^2},
		$$
		whence $\lim_n \|\vp_{\eps_n}-\vp\|_{L^\infty}=0$.

		Next, we establish the limiting form of \eqref{845}, which will be used several times below. For $\eta=(h,k)$, introduce the quadratic form (with the limiting $\vp, \psi, c$)
		\begin{equation}
			\label{150}
			q[\eta,\eta]:=\int \((h')^2+(c-3a-3\vp)h^2-2(b+\psi)hk+(c-a-\vp)k^2\) dx,
		\end{equation}
		which is well-defined for $\eta\in X_1$, as $h,k\in L^\infty$ and $\psi\in L^2$, and denote by $q[\cdot,\cdot]$ the corresponding bilinear form. We claim that
		\begin{equation}
			\label{152}
			q[\eta,\eta]\geq 0, \ \ \textup{for all} \ \ \eta\in X_1: \dpr{\eta}{\Phi}=0.
		\end{equation}
		Indeed, fix such $\eta$, and let
		$$
		\theta_n:=\f{\dpr{\eta}{\Phi_{\eps_n}}}{\la}, \ \ \eta_n:=\eta-\theta_n\Phi_{\eps_n}\in X_1.
		$$
		Then, $\eta_n\perp \Phi_{\eps_n}$ and, since $\vp_{\eps_n}\to\vp$ in $L^2$ and $\psi_{\eps_n}\rightharpoonup \psi$,
		$$
		\lim_n\theta_n=\f{\dpr{\eta}{\Phi}}{\la}=0.
		$$
		Denote by $q_n[\cdot,\cdot]$ the bilinear form of $\ch_{\eps_n}$ on $X_1$, so that $q_n[\eta,\eta]=\dpr{\ch_{\eps_n}\eta}{\eta}$. By \eqref{845},
		$$
		0\leq q_n[\eta_n,\eta_n]=q_n[\eta,\eta]-2\theta_n q_n[\eta,\Phi_{\eps_n}]+\theta_n^2 q_n[\Phi_{\eps_n},\Phi_{\eps_n}].
		$$
		The coefficients $c_{\eps_n}-3a-3\vp_{\eps_n}$ and $c_{\eps_n}-a-\vp_{\eps_n}$ are bounded in $L^\infty$, uniformly in $n$, by \eqref{3cl} and \eqref{45}. Also, by Cauchy-Schwarz and \eqref{3cl},
		$$
		\left|\eps_n\int k'\psi_{\eps_n}' dx\right|\leq \sqrt{\eps_n}\|k'\| \(\eps_n\|\psi_{\eps_n}'\|^2\)^{\f{1}{2}}\leq C, \ \ \left|\int (b+\psi_{\eps_n})\psi_{\eps_n}\vp_{\eps_n} dx\right|\leq C\|\vp_{\eps_n}\|_{L^\infty}\leq C,
		$$
		and similarly for the remaining terms. Thus, $q_n[\eta,\Phi_{\eps_n}]$ and $q_n[\Phi_{\eps_n},\Phi_{\eps_n}]$ are bounded uniformly in $n$, whence
		$$
		q_n[\eta_n,\eta_n]=q_n[\eta,\eta]+o(1).
		$$
		On the other hand,
		\begin{eqnarray*}
			q_n[\eta,\eta] &=& \eps_n\|k'\|^2+\int \((h')^2+(c_{\eps_n}-3a-3\vp_{\eps_n})h^2-2(b+\psi_{\eps_n})hk\) dx+ \\
			&+& \int (c_{\eps_n}-a-\vp_{\eps_n})k^2 dx\to q[\eta,\eta],
		\end{eqnarray*}
		since $c_{\eps_n}\to c$, $\vp_{\eps_n}\rightrightarrows \vp$, $\psi_{\eps_n}\rightharpoonup\psi$ and $hk\in L^2$. All in all,
		$$
		q[\eta,\eta]=\lim_n q_n[\eta_n,\eta_n]\geq 0,
		$$
		which is \eqref{152}.
		
		Incidentally, the next argument (which establishes $c-a-\vp\geq 0$) is nothing but \eqref{152} for $\eta=(0,k)$.
		
		We now  show that $c-a-\vp(x)\geq 0$ for all $x\in [0,2T]$.  Assume, for a contradiction, that $c-a-\vp(x_0)<0$ for some $x_0$. Since $\vp$ is continuous, there is an interval $I_0\ni x_0$ and $\de>0$, so that $c-a-\vp<-\de$ on $I_0$. The space $C_0^\infty(I_0)$ is however infinite dimensional, so there is $k\in C_0^\infty(I_0)$, $k\neq 0$, so that $\int k\, dx=\int k\psi\, dx=0$. Then, $\eta:=(0,k)\in X$, $\dpr{\eta}{\Phi}=\int k\psi=0$. Define 
		$$
		k_\eps:=k- \f{\dpr{k}{\psi_\eps}}{\|\psi_\eps\|^2}\psi_\eps\perp \psi_\eps, 
		$$
		but also  note 
		$$
		\dpr{k}{\psi_\eps}=\dpr{k}{\psi}+\dpr{k}{\psi_\eps-\psi}=\dpr{k}{\psi_\eps-\psi}= o(1).
		$$
		Thus, as  $\|\psi_\eps\|$ is away from zero,
		$$
		k_\eps=k+o(1) \ \ \textup{in} \ \ L^2.
		$$
		We have  now for $\eta_\eps=(0, k_\eps)\perp \Phi_\eps$, and by \eqref{845}, 
		$$
		\dpr{\ch_\eps\eta_\eps}{\eta_\eps}=\eps \|k_\eps'\|^2+ \int  (c_\eps-a-\vp_\eps)k_\eps^2 dx\geq 0.
		$$
		But, 
		\begin{eqnarray*}
			& &  \eps \|k_\eps'\|^2\leq C(\eps  \|k'\|^2+   o(1) \eps  \|\psi_\eps'\|^2), \\
			& & \int (c_\eps-a-\vp_\eps)k_\eps^2 dx=\int_{I_0} (c-a-\vp)k^2 dx+o(1) \leq -\de \int k^2 +o(1).
		\end{eqnarray*}
		It follows that (recall by \eqref{3cl}, $\eps \|\psi_\eps'\|^2\leq C$), 
		$$
		0\leq \lim_{\eps\to 0+} \dpr{\ch_\eps\eta_\eps}{\eta_\eps} \leq  -\de \int k^2,
		$$
		a contradiction. This confirms our claim $c-a-\vp(x)\geq 0$.   
		
		Recalling that $\vp$ is a continuous function, we now show that actually $c-a-\vp(x)>0$ for all $x\in [0,2T]$. Assume for a contradiction that it is not. Then, there is  $x_0\in [0,2T]$, so that $c-a-\vp(x_0)=0$. Pick the left-most such point\footnote{If $x_0=0$, then pick the right-most point, $x_0<2T$ and then, consider the right half-neighborhood $(x_0, x_0+\ga)$}, if several are present. Since $c-a-\vp(x)\geq 0$, it follows that  $\vp(x_0)=\max_{x\in [0,2T]}\vp(x)$. From the second equation in \eqref{88}, write for a.e. $x: \vp(x)<\max_{x\in [0,2T]}\vp(x)$,
		\begin{equation}
			\label{90}
			\psi(x)=\f{b \vp(x)-N}{c-a-\vp(x)}.
		\end{equation}
		Consider the numerator  $N-b \vp(x)$. If $N-b\vp(x_0)\neq 0$, we have at least one sided neighborhood $(x_0-\ga, x_0)$,  where say $|N-b\vp(x)|\geq A>0$, and so on the same neighborhood,
		$$
		|c-a-\vp(x)|=|(c-a-\vp(x))-(c-a-\vp(x_0))|=|\vp(x)-\vp(x_0)|\leq L|x-x_0|,
		$$
		since $\vp$ is Lipschitz. So, 
		$$
		|\psi(x)|\geq \frac{A}{L|x-x_0|},
		$$
		on a one sided neighborhood of $x_0$. But this contradicts the $L^2$ bound on $\psi$, because
		$$
		\infty=\frac{A^2}{L^2}\int_{x_0-\ga}^{x_0} \frac{1}{(x-x_0)^2} dx\leq \int_0^{2T} \psi^2(x) dx<\infty. 
		$$
		Thus, $N-b\vp(x_0)=0$.

		Since $\vp(x_0)=c-a$, the condition $N-b\vp(x_0)=0$ means $N=b(c-a)$. The second equation in \eqref{88} can be written in the equivalent form
		\begin{equation}
			\label{155}
			(c-a-\vp(x))(\psi(x)+b)=b(c-a)-N=0, \ \ \textup{a.e.} \ x\in [0,2T].
		\end{equation}
		Let
		$$
		Z:=\{x\in [0,2T]: c-a-\vp(x)=0\}=\{x: \vp(x)=\max\vp\},
		$$
		a closed set.  
		
		By \eqref{155}, $\psi=-b$ a.e. on $[0,2T]\setminus Z$. If $|Z|=0$, then $\psi=-b$ a.e., whence
		$$
		\int \psi dx=-2Tb\neq 0,
		$$
		in contradiction with $\int \psi dx=0$. So, assume $|Z|>0$. We show that $\psi=-b$ a.e. on $Z$ as well, which leads to the same contradiction.
		
		To this end, take $\eta=(h,tk)$, $t\in\rone$, in \eqref{152}, where
		$$
		h\in H^1_0, \ \ \dpr{h}{\vp}=0, \ \ \ k\in H^1_0, \ \ \dpr{k}{\psi}=0.
		$$
		We obtain
		\begin{equation}
			\label{157}
			q[(h,0),(h,0)]-2t\int (b+\psi)hk dx+t^2\int (c-a-\vp)k^2 dx\geq 0.
		\end{equation}
		By the standard fact that $H^1_0\cap\{\psi\}^\perp$ is dense in $L^2_0\cap\{\psi\}^\perp$, and since for fixed $h$ the left-hand side of \eqref{157} is continuous in $k$ with respect to the $L^2$ norm (as $(b+\psi)h\in L^2$ and $c-a-\vp\in L^\infty$), \eqref{157} extends to all $k\in L^2_0\cap\{\psi\}^\perp$, and in particular to functions $k$ supported in $Z$, which are in general not in $H^1$.
		
		Now, take $k\in L^2$, supported in $Z$, with
		$$
		\int_Z k dx=\int_Z k\psi dx=0.
		$$
		Clearly, the last term in \eqref{157} vanishes by support considerations. Next, as $t\in \rone$ is arbitrary, we conclude that
		$$
		\dpr{(b+\psi)k}{h}=0.
		$$
		This means that $(b+\psi)k\perp h$, whenever $h\in H^1_0, h\perp \vp$. So, there must be constants $\zeta_1, \zeta_2$, so that 
		$$
		(b+\psi(x))k(x) = \zeta_1 \vp(x)+\zeta_2, \ \ \textup{a.e.} \ x\in [0,2T].
		$$
		Indeed, $(b+\psi)k\in L^1$, so $\ell(h):=\dpr{(b+\psi)k}{h}$ is a linear functional on $H^1_{per}[0,2T]\subset L^\infty$, which vanishes on the subspace $\{h: \int h=0, \dpr{h}{\vp}=0\}$ of co-dimension at most two. Hence, $\ell(h)=\zeta_2\int h+\zeta_1\dpr{\vp}{h}$ for some constants $\zeta_1, \zeta_2$, that is $\int ((b+\psi)k-\zeta_1\vp-\zeta_2)h dx=0$ for all $h\in C^\infty_{per}[0,2T]$, which is the claim.
		Taking dot product with $1$, we see that 
		$$
		2T\zeta_2 = \dpr{(b+\psi)k}{1}=0, 
		$$
		whence $\zeta_2=0$. This implies that $(b+\psi(x))k(x) = \zeta_1 \vp(x)$. We claim that $\zeta_1\vp\equiv 0$. Indeed, if $Z=[0,2T]$, then $\vp=\max\vp$ is a constant, and as $\int\vp=0$, $\vp\equiv 0$. If $Z\neq [0,2T]$, then since $k=0$ on $Z^c$, we get $\zeta_1\vp=0$ a.e. on the non-empty open set $Z^c$. If $\zeta_1\neq 0$, then $\vp=0$ on $Z^c$, and by continuity on its closure. As $Z\neq\emptyset$ ($x_0\in Z$),   the closure of $Z^c$ intersects $Z$, whence $\max\vp=0$. So, $\vp\leq 0$ and $\int \vp=0$, whence $\vp\equiv 0$. In all cases $\zeta_1\vp\equiv 0$, and we have
		\begin{equation}
			\label{210} 
			(b+\psi(x))k(x)=0, \ \ \textup{a.e.} \ 0\leq x\leq 2T.
		\end{equation}		
		Since $k$ is an arbitrary function in $L^2(Z)$, with $\dpr{k}{1}=\dpr{k}{\psi}=0$ (an infinite dimensional space, if $|Z|>0$), we show below that this is only possible, if $(b+\psi(x))=0$ a.e. on $Z$. 
		
		Indeed, assume that $Z':=\{x\in Z: b+\psi(x)\neq 0\}$ has positive measure, and split it into three disjoint sets $A_1, A_2, A_3: Z'=A_1\cup A_2\cup A_3$, so that
$$
|A_1|=|A_2|=|A_3|=\f{1}{3}|Z'|>0.
$$
Then, consider  the step  function  $k:=\sum_{i=1}^3 \al_i \chi_{A_i}$, which satisfies $\dpr{k}{1}=\dpr{k}{\psi}=0$, with $(\al_1,\al_2,\al_3)\neq 0$.  Indeed, as we need to solve the system 
		$$
		\begin{cases}
			\al_1+\al_2=-\al_3 \\
			\al_1 \int_{A_1} \psi+ 	\al_2 \int_{A_2} \psi=	-\al_3 \int_{A_3} \psi
		\end{cases}. 
		$$
		Either $\int_{A_1} \psi=\int_{A_2} \psi$, and then, we choose $(\al_1,\al_2,\al_3)=(1,-1,0)$, or Cramer's rule provides a unique solution $(\al_1, \al_2, 1)$. Either way, there is a solution with  $(\al_1,\al_2,\al_3)\neq 0$. However, plugging this particular $k$ in \eqref{210}, squaring and integrating leads to
		$$
		\sum_{j=1}^3 \al_j^2 \int_{A_j} (b+\psi(x))^2dx =0,
		$$
		which is a contradiction, since $(\al_1,\al_2,\al_3)\neq 0$. 
		
		Thus, $\psi=-b$ a.e. on $Z$. Since also $\psi=-b$ a.e. on $[0,2T]\setminus Z$, by \eqref{155}, we conclude $\psi=-b$ a.e. on $[0,2T]$, whence
		$$
		\int \psi dx=-2Tb\neq 0,
		$$
		a contradiction with $\int\psi dx=0$.
		So, we have shown that $c-a-\vp(x)>0$, which is \eqref{110}.
		
		We now show that $\psi_{\eps_j}\to \psi$ in $L^2$. We start with the second equation in \eqref{84} for $\eps=\eps_n$, and we take a dot product with $\psi_{\eps_n}$. We have
		\begin{equation}
			\label{100}
			\eps_n \|\psi'_{\eps_n}\|_{L^2}^2+\int_0^{2T} (c_{\eps_n}-a-\vp_{\eps_n})\psi_{\eps_n}^2 -b \int_0^{2T} \vp_{\eps_n} \psi_{\eps_n}=0,
		\end{equation}
		since $\int \psi_{\eps_n}=0$. Clearly, since $\lim_n \|\vp_{\eps_n}-\vp\|_{L^2}=0$, and $\psi_{\eps_n}\rightharpoonup \psi$, 
		\begin{eqnarray*}
			& & \lim_n \int_0^{2T} \vp_{\eps_n} \psi_{\eps_n} = \lim_n \int_0^{2T} (\vp_{\eps_n}-\vp) \psi_{\eps_n}+\lim_n \int_0^{2T} \vp \psi_{\eps_n}=\int_0^{2T} \vp \psi, \\
			& & \int_0^{2T} (c_{\eps_n}-a-\vp_{\eps_n})\psi_{\eps_n}^2=\int_0^{2T} (c-a-\vp)\psi_{\eps_n}^2+o(1), \\
			& &\lim_n  \int_0^{2T} (c-a-\vp)\psi_{\eps_n}^2 = \int_0^{2T} (c-a-\vp)\psi^2+\dpr{(c-a-\vp)}{\si} 
		\end{eqnarray*} 
		where in the last one, we have used \eqref{95}. 
		All in all, $\limsup_n$ in \eqref{100} yields 
		\begin{equation}
			\label{f:10}
			\limsup_n 	\eps_n \|\psi'_{\eps_n}\|_{L^2}^2  +\dpr{(c-a-\vp)}{\si}+ \int_0^{2T} (c-a-\vp)\psi^2- b \int_0^{2T} \vp \psi\leq 0
		\end{equation}
		On the other hand, taking a dot product with $\psi$ in the second equation of \eqref{88} produces the identity
			\begin{equation}
			\label{f:11}
		\int_0^{2T} (c-a-\vp)\psi^2- b \int_0^{2T} \vp \psi=0.
	\end{equation}
		Thus, combining \eqref{f:10} and \eqref{f:11} yields 
		$$
		\limsup_n 	\eps_n \|\psi'_{\eps_n}\|_{L^2}^2  +\dpr{(c-a-\vp)}{\si}\leq 0.
		$$
		Recall however that $\si\geq 0$, $c-a-\vp>0$, so $\dpr{(c-a-\vp)}{\si}\geq 0$. 
		It follows that $\lim_n 	\eps_n \|\psi'_{\eps_n}\|_{L^2}^2=0$ as well as $\si=0$. As we have argued in the paragraph after \eqref{95}, this implies the strong convergence $\lim_n \|\psi_{\eps_n}-\psi\|_{L^2}=0$. 
		
		It is now clear that $\Phi=(\vp,\psi)\in X$ and
		$$
		I[\vp, \psi]=\lim_n I[\vp_{\eps_n}, \psi_{\eps_n}]=\la.
		$$
		Note that we cannot yet claim $J[\vp_{\eps_n}, \psi_{\eps_n}]\to J[\vp,\psi]$, as we only know $\vp_{\eps_n}\rightharpoonup \vp$ weakly in $H^1$. Write
		$$
		J[u,v]=\|u'\|^2+R[u,v], \ \ R[u,v]:=-\int (u^3+uv^2+2buv+3au^2+av^2) dx.
		$$
		Since $\vp_{\eps_n}\rightrightarrows \vp$ and $\psi_{\eps_n}\to \psi$ in $L^2$, we have $R[\Phi_{\eps_n}]\to R[\Phi]$. Then, by Proposition \ref{le:40} and $\eps_n\|\psi_{\eps_n}'\|^2\to 0$,
		$$
		m(\la)=\lim_n m_{\eps_n}(\la)=\lim_n \(\|\vp_{\eps_n}'\|^2+\eps_n\|\psi_{\eps_n}'\|^2+R[\Phi_{\eps_n}]\)=\lim_n \|\vp_{\eps_n}'\|^2+R[\Phi],
		$$
		whence the limit $\lim_n \|\vp_{\eps_n}'\|^2$ exists. By the lower semi-continuity of the norm with respect to weak convergence, 
		$$
		\|\vp'\|^2\leq \lim_n \|\vp_{\eps_n}'\|^2,
		$$
		whence $J[\Phi]\leq m(\la)$. On the other hand, $\Phi\in X$, $I[\Phi]=\la$, so $J[\Phi]\geq m(\la)$. Thus, $J[\Phi]=m(\la)$, that is $(\vp, \psi)$ is indeed a constrained minimizer of the variational problem \eqref{40}. Moreover,
		$$
		\lim_n \|\vp_{\eps_n}'\|=\|\vp'\|,
		$$
		which together with $\vp_{\eps_n}'\rightharpoonup \vp'$ implies $\vp_{\eps_n}\to \vp$ in $H^1$, as claimed in the statement.
	\end{proof}

\subsection{Properties of the limit profile  $(\vp, \psi)$}

	We now collect the properties of the minimizer $\Phi=(\vp,\psi)$, constructed in Proposition \ref{prop:18}, which are needed in the sequel. 
	\begin{proposition}
		\label{prop:19}
		Let $b\neq 0$, $a\in \rone$, $T>0$, $\la>0$, and let $\Phi=(\vp,\psi)$ and $c$ be as in Proposition \ref{prop:18}. Then, 
		\begin{itemize}
			\item $c-a-\vp(x)>0$ for all $x\in [0,2T]$, that is \eqref{110} holds. 
			\item $\vp, \psi\in C^\infty[0,2T]$. In particular, $\Phi\in X_1=H^1_0\times H^1_0$. 
			\item $(\vp,\psi)$ satisfies the profile system
			\begin{equation}
				\label{188}
				\begin{cases}
					\vp''+(3a-c)\vp+\f{3}{2}\vp^2+b\psi+\f{1}{2}\psi^2=M, \\
					\psi(x)=\f{N-b\vp(x)}{a-c+\vp(x)}, 
				\end{cases}
			\end{equation}
			where 
			$$
			M=\f{1}{2T}\int \(\f{3}{2}\vp^2+\f{1}{2}\psi^2\) dx, \ \ N=\f{1}{2T}\int \vp\psi dx.
			$$
			\item The constant $c$ is the Lagrange multiplier of \eqref{40}, namely $J'(\Phi)\eta+2c\dpr{\Phi}{\eta}=0$ for all $\eta\in X_1$, and $c=-\f{J'(\Phi)\Phi}{2\la}$. 
			\item Neither $\vp$, nor $\psi$ vanishes identically. 
		\end{itemize}
	\end{proposition}
	\begin{proof}
		The inequality \eqref{110} was established in Proposition \ref{prop:18}. Next, in the proof of Proposition \ref{prop:18}, we have shown that $\si=0$, whence \eqref{88} becomes \eqref{188}. The formulas for $M, N$ follow by passing to the limit in the formulas for $M_{\eps_n}, N_{\eps_n}$ in the proof of Proposition \ref{le:40}, since $\vp_{\eps_n}\to \vp$, $\psi_{\eps_n}\to \psi$ in $L^2$ and $\vp_{\eps_n}\rightrightarrows \vp$. 
		
		Regarding the smoothness, since $c-a-\vp>0$ and $\vp\in W^{1,\infty}$ (as $\vp$ is Lipschitz), the second equation in \eqref{188} gives $\psi\in W^{1,\infty}$, then the first one gives $\vp\in W^{3,\infty}$, and bootstrapping, $\vp,\psi\in C^\infty[0,2T]$. As $\int\psi=0$, it follows that $\psi\in H^1_0$, whence $\Phi\in X_1$. 
		
		For the Lagrange multiplier, fix $\eta\in X_1$ and pass to the limit in \eqref{86}. Since $\vp_{\eps_n}\to\vp$ in $H^1$, $\vp_{\eps_n}\rightrightarrows \vp$, $\psi_{\eps_n}\to \psi$ in $L^2$ and 
		$$
		\left|\eps_n\int \psi_{\eps_n}' k' dx\right|\leq \sqrt{\eps_n}\|k'\|\(\eps_n\|\psi_{\eps_n}'\|^2\)^{\f{1}{2}}\to 0,
		$$
		we obtain $J'(\Phi)\eta+2c\dpr{\Phi}{\eta}=0$. Taking $\eta=\Phi$, and recalling $\|\Phi\|^2=\la$, yields the formula for $c$. 
		
		Finally, if $\psi\equiv 0$, the second equation in \eqref{88} gives $b\vp=N$, whence $\vp=const.=0$, as $\int\vp=0$, in contradiction with $\|\vp\|^2+\|\psi\|^2=\la>0$. Similarly, if $\vp\equiv 0$, then $(a-c)\psi=N$, whence $\psi$ is a constant (recall $c-a>0$ by \eqref{110}) and so $\psi\equiv 0$, again a contradiction. 
	\end{proof}

	\subsection{Stability of the waves}
	\label{sec:3.4}
	Now that we know that the pair $(\vp, \psi)$ is a constrained minimizer of \eqref{40}, we establish the pertinent spectral information. 
	\begin{lemma}
		\label{le:78} 
		The self-adjoint linearized operator $\ch$, introduced in \eqref{5.3} enjoys the property 
		\begin{equation}
			\label{120} 
			\ch|_{\left\{\begin{array}{c}
					\vp \\\psi
				\end{array}\right\}^\perp}\geq 0.
		\end{equation}
	\end{lemma}
	\begin{proof}
		
		The property \eqref{120} is understood in the sense of quadratic forms, namely
		$$
		\dpr{\ch\eta}{\eta}=q[\eta,\eta]\geq 0, \ \ \textup{for all} \ \ \eta\in X: \dpr{\eta}{\Phi}=0,
		$$
		where $q$ is the quadratic form introduced in \eqref{150}, which is exactly the quadratic form of the operator $\ch$ in \eqref{5.3}. By \eqref{152}, this holds for all $\eta\in X_1$, $\eta\perp \Phi$. It remains to extend it to $X$ by density. By Proposition \ref{prop:19}, $\vp, \psi\in H^1_0\subset L^\infty$, whence by \eqref{45},
		$$
		|q[\eta,\eta]|\leq C\|\eta\|_X^2,
		$$
		and so $q$ is continuous on $X$. Fix $\eta\in X$, $\eta\perp\Phi$, and take $\eta_m\in X_1$, $\eta_m\to \eta$ in $X$. Since $\Phi\in X_1$, the functions
		$$
		\tilde{\eta}_m:=\eta_m-\f{\dpr{\eta_m}{\Phi}}{\la}\Phi
		$$
		belong to $X_1$, $\tilde{\eta}_m\perp \Phi$, and $\tilde{\eta}_m\to \eta$ in $X$, as $\dpr{\eta_m}{\Phi}\to \dpr{\eta}{\Phi}=0$. Thus,
		$$
		q[\eta,\eta]=\lim_m q[\tilde{\eta}_m,\tilde{\eta}_m]\geq 0.
		$$
		
		Alternatively, one can repeat verbatim the argument for \eqref{845}, with $\eps=0$ and $X$ in place of $X_1$, since $\Phi$ is a constrained minimizer of \eqref{40}, by Proposition \ref{prop:18}, and since $J\in C^\infty(X)$.
		
	\end{proof}
	
	We now apply  Proposition \ref{cor:101}, for $\cq=\ch$ and $\vec{\eta}= \left(\begin{array}{c}
		\vp \\ \psi
	\end{array}\right)$. Taking into account \eqref{120}, together with $\ch\eta'=0$, from \eqref{115} yields the stability of the waves, as stated in Theorem \ref{theo:20}.

	\section{Stability of the semi-simple periodic traveling waves}
	\label{sec:4}
	
	We work with the eigenvalue problem \eqref{4.2}. We apply the results of Proposition \ref{cor:101} to it, with $\cq=\ch_0$, and 
	$\eta=\left( \begin{array}{c} \vp\\0\end{array} \right)$. By \eqref{260}, we have that $\ch_0[\eta']=0$, so it suffices  to check that 
	$$
	\begin{pmatrix} \mathcal{L} & 0\\ 0& c-\varphi  \end{pmatrix}|_{\left( \begin{array}{c} \vp\\0\end{array} \right)^\perp}\geq 0.
	$$
	To this end, suppose that $\left( \begin{array}{c} f_1\\f_2\end{array} \right) \perp \left( \begin{array}{c} \vp\\0\end{array} \right)$, that is $\dpr{f_1}{\vp}=0$. We need to show  that 
$$
	\dpr{	\begin{pmatrix} \mathcal{L} & 0\\ 0& c-\varphi  \end{pmatrix}\left( \begin{array}{c} f_1\\f_2\end{array} \right) }{\left( \begin{array}{c} f_1\\f_2\end{array} \right) }=\dpr{\cl f_1}{f_1}+\int (c-\vp) f_2^2 dx \geq 0.
	$$
	Since $c-\vp>0$, it clearly suffices to prove  that for all $f_1\perp \vp$, 
	$
		\dpr{\cl f_1}{f_1}\geq 0.
	$
	In other words, it suffices  to show 
	$$
	\cl|_{\{\vp\}^\perp}\geq 0.
	$$
	(Note that $\dpr{\ch_0 f}{f}=\dpr{\ch f}{f}$ for $f\in L^2_0\times L^2_0$.) But this is exactly the setup of Corollary \ref{cor:20}, if we manage to prove 
	\begin{equation}
		\label{270} n(\cl)=1, \ \ \dpr{\cl^{-1} \vp}{\vp}<0. 
	\end{equation} 
This is what we do next.

We start by collecting the necessary information about the waves and the operator $\cl$. Recall from \eqref{2.2f}, \eqref{2.2g} that 
$$
\vp(x)=\vp_0+(\vp_1-\vp_0)cn^2(\alpha x,\kappa), \ \ \vp_1-\vp_0=4\alpha^2\kappa^2, \ \ 4\alpha^2=2\vp_1+\vp_0-c, \ \ \alpha=\f{K(\kappa)}{T},
$$
where $K(\kappa), E(\kappa)$ denote the complete elliptic integrals of the first and second kind. Writing $\vp_0=\alpha^2 s$, the second equation in \eqref{2.2c}, with $\vp_-=\vp_1-4\alpha^2$, becomes 
$$
3s^2+8(2\kappa^2-1)s-16\kappa^2(1-\kappa^2)=0.
$$
 Its positive root (recall $\vp_0>0$) is 
$$
s(\kappa)=\f{4}{3}\left(1-2\kappa^2+\sqrt{1-\kappa^2+\kappa^4}\right), 
$$
whence, by the first equation in \eqref{2.2c},
$$
c=3\vp_0+8\alpha^2\kappa^2-4\alpha^2=4\alpha^2\sqrt{1-\kappa^2+\kappa^4}.
$$
In particular,
$$
c-3\vp_1=\vp_0-\vp_1-4\alpha^2=-\alpha^2(4+4\kappa^2),
$$
and so, with $y=\alpha x$, 
$$
c-3\vp=c-3\vp_1+3(\vp_1-\vp_0)sn^2(\alpha x,\kappa)=\alpha^2\left[12\kappa^2 sn^2(y,\kappa)-(4+4\kappa^2)\right].
$$
Thus, 
\begin{equation}
	\label{272}
	\cl=\alpha^2\left(\La-(4+4\kappa^2)\right), \ \ \La:=-\p_y^2+12\kappa^2 sn^2(y,\kappa), 
\end{equation}
where $\La$ is the Lam\'e operator, with periodic boundary conditions on $[-K(\kappa), K(\kappa)]$. It is well-known, see \cite{Ince}, 
that the first three eigenvalues of $\La$ are simple, and they are given, together with the corresponding eigenfunctions, by 
$$
\begin{array}{ll}
	\mu_{0}=2+5\kappa^2-2\sqrt{1-\kappa^2+4\kappa^4}, & \chi_{0}(y)=dn(y)\left[1-\(1+2\kappa^2-\sqrt{1-\kappa^2+4\kappa^4}\)sn^2(y)\right], \\
	\mu_{1}=4+4\kappa^2, & \chi_{1}(y)=sn(y) cn(y) dn(y)=-\f{1}{2}\f{d}{dy} cn^2(y), \\
	\mu_{2}=2+5\kappa^2+2\sqrt{1-\kappa^2+4\kappa^4}, & \chi_{2}(y)=dn(y)\left[1-\(1+2\kappa^2+\sqrt{1-\kappa^2+4\kappa^4}\)sn^2(y)\right].
\end{array}
$$
Note that $\mu_0<\mu_1<\mu_2$. 

We first show that $n(\cl)=1$. By \eqref{272}, the eigenvalues of $\cl$ are $\alpha^2(\mu-\mu_1)$, $\mu\in \si(\La)$. Since $\mu_0<\mu_1<\mu_2$ are the three lowest eigenvalues of $\La$, and they are simple, we conclude that the only negative eigenvalue for $\cl$ is  $\alpha^2(\mu_0-\mu_1)<0$, while the second smallest  is zero, and all else are positive. So, $n(\cl)=1$ and $Ker[\cl]=span[\chi_1(\alpha\cdot)]=span[\vp']$. In particular, $\vp\perp Ker[\cl]$, so that $\cl^{-1}\vp$ is well-defined, and we take it to be the unique even solution.

Next, we compute $\dpr{\cl^{-1}\vp}{\vp}$. Throughout the rest of this section, $\dpr{f}{g}=\int_{-T}^T f(x) g(x) dx$; this is needed, as the function $\phi$ below is not periodic. We have $\cl\vp'=0$. By D'Alembert's formula, the function 
$$
\phi(x) = \vp'(x)\int^{x}\f{1}{\vp'^2(s)}ds, \ \ \ \left| \begin{array}{cc} \vp'& \phi \\ \vp'' & \phi'\end{array}\right|=1,
$$
is the other linearly independent solution of $\cl \phi = 0$. Thus, by the variation of constants formula, 
\begin{equation}
	\label{276}
	\cl^{-1} f = \vp'(x)\int_{0}^{x}\phi(s)f(s)ds-\phi(x)\int_{0}^{x}\vp'(s)f(s)ds+C_f\phi(x), 
\end{equation}
where $C_f$ is chosen so that $\cl^{-1}f$ is periodic, with the same period as $\vp$. For $f$ even, $\cl^{-1}f$ in \eqref{276} is even, and it is $2T$-periodic if and only if $(\cl^{-1}f)'(T)=0$. Since $\vp'(T)=0$, this gives
$$
C_f=\int_{0}^{T}\vp' f dx-\f{\vp''(T)}{2\phi'(T)}\dpr{\phi}{f}.
$$
Formally, since $\vp'$ has zeros, using the identities
$$
\f{1}{sn^2(y,\kappa)}=-\f{1}{dn(y, \kappa)}\f{\p}{\p y}\f{cn(y, \kappa)}{sn(y, \kappa)}, \ \ \f{1}{cn^2(y,\kappa)}=\f{1}{dn(y, \kappa)}\f{\p}{\p y}\f{sn(y, \kappa)}{cn(y, \kappa)},
$$
and integrating by parts, we get
\begin{equation}
	\label{277}
	\phi(x) =\f{1}{2\alpha^2 (\vp_1-\vp_0)}\left[\f{1-2sn^2(\alpha x)}{dn^2(\alpha x)}-3\alpha\kappa^2sn(\alpha x)cn(\alpha x)dn(\alpha x)\int_{0}^{x}\f{1-2sn^2(\alpha s)}{dn^4(\alpha s)}ds\right].
\end{equation}
(We have checked directly that \eqref{277} solves $\cl\phi=0$, with Wronskian $\vp'\phi'-\vp''\phi=1$.) Note that $\phi$ is even, and that it is not periodic, due to the secular term in \eqref{277}. 

For $j=0,1,2,3$, introduce 
\begin{eqnarray}
	\label{278}
	& & R_0:=\int_{-K(\kappa)}^{K(\kappa)}\f{1-2sn^2y}{dn^4y}dy, \\
	\nonumber
	& & S_j:=\f{1}{2j+2}\int_{-K(\kappa)}^{K(\kappa)}\f{(1-2sn^2y)\, cn^{2j}y\left[(2j+2)(1-\kappa^2)+(2j-1)\kappa^2 cn^2y\right]}{dn^4y}dy.
\end{eqnarray}
Since
$$
sn(y) cn^{2j+1}(y) dn(y)=-\f{1}{2j+2}\f{d}{dy} cn^{2j+2}(y)
$$
and $cn(\pm K)=0$, an integration by parts in \eqref{277}, together with $dn^2=1-\kappa^2+\kappa^2cn^2$, yields 
\begin{equation}
	\label{279}
	\dpr{\phi}{cn^{2j}(\alpha\cdot)}=\f{S_j}{2\alpha^3(\vp_1-\vp_0)}, \ \ j=0,1,2,3.
\end{equation}
Next, $\vp(T)=\vp_0$, $\vp''(T)=2\alpha^2(\vp_1-\vp_0)(1-\kappa^2)$, and from \eqref{277}, 
$$
\phi'(T)=\f{3\kappa^2(1-\kappa^2)}{2\alpha(\vp_1-\vp_0)}\int_{0}^{K(\kappa)}\f{1-2sn^2y}{dn^4y}dy=\f{3\kappa^2(1-\kappa^2)}{4\alpha(\vp_1-\vp_0)}R_0. 
$$
A direct numerical evaluation shows that $R_0<0$ for all $\kappa\in (0,1)$ (note that $R_0\to 0$ as $\kappa\to 0+$), so that $\phi'(T)\neq 0$, $C_f$ is well-defined, and 
\begin{equation}
	\label{281}
	\f{\vp''(T)}{2\phi'(T)}=\f{4\alpha^3(\vp_1-\vp_0)^2}{3\kappa^2 R_0}.
\end{equation}
We now evaluate $\cl^{-1}\vp$. Since $\int_0^x \vp'(s)\vp(s) ds=\f{\vp^2(x)-\vp_1^2}{2}$, \eqref{276} gives 
$$
\cl^{-1}\vp=\vp'(x)\int_0^x \phi(s)\vp(s) ds-\f{\vp^2(x)-\vp_1^2}{2}\phi(x)+C_\vp \phi(x), \ \ C_\vp=\f{\vp_0^2-\vp_1^2}{2}-\f{\vp''(T)}{2\phi'(T)}\dpr{\phi}{\vp}.
$$
Integrating by parts,
$$
\int_{-T}^T \vp\vp'\int_0^x \phi\vp ds dx=\f{\vp_0^2}{2}\dpr{\phi}{\vp}-\f{1}{2}\dpr{\phi}{\vp^3}.
$$
Putting it all together, we obtain 
$$
\dpr{\cl^{-1}\vp}{\vp}=-\dpr{\phi}{\vp^3-\vp_0^2\vp}-\f{\vp''(T)}{2\phi'(T)}\dpr{\phi}{\vp}^2.
$$
Next, we write $\vp-\vp_0=(\vp_1-\vp_0) cn^2(\alpha x)$, so that 
$$
\vp^3-\vp_0^2\vp=2\vp_0^2(\vp_1-\vp_0) cn^2(\alpha x)+3\vp_0(\vp_1-\vp_0)^2 cn^4(\alpha x)+(\vp_1-\vp_0)^3 cn^6(\alpha x).
$$
We now use \eqref{279}, \eqref{281}, $\vp_0=\alpha^2 s(\kappa)$ and $\vp_1-\vp_0=4\alpha^2\kappa^2$. We obtain the following explicit formula 
\begin{equation}
	\label{282}
	\dpr{\cl^{-1}\vp}{\vp}=-\alpha\, \cg(\kappa), \ \ \cg(\kappa):=s^2 S_1+6\kappa^2 s S_2+8\kappa^4 S_3+\f{(s S_0+4\kappa^2 S_1)^2}{3\kappa^2 R_0},
\end{equation}
where
$$
s=s(\kappa)=\f{4}{3}\left(1-2\kappa^2+\sqrt{1-\kappa^2+\kappa^4}\right)
$$
and $S_j=S_j(\kappa)$, $R_0=R_0(\kappa)$ are given in \eqref{278}. Note that $\cg$ depends only on $\kappa$, while $\alpha=\f{K(\kappa)}{T}>0$. 

\begin{figure}[h]
	\centering
	\includegraphics[width=0.75\textwidth]{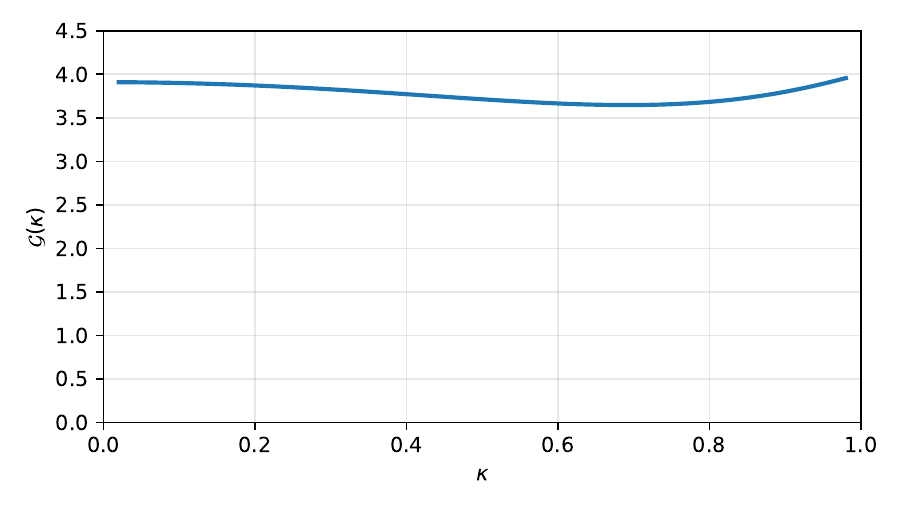}
	\caption{The function $\cg(\kappa)$, defined in \eqref{282}, $\kappa\in (0,1)$. It stays positive, which implies $\dpr{\cl^{-1}\vp}{\vp}<0$.}
	\label{fig:10}
\end{figure}

\begin{proof}[Proof of \eqref{270}]
We have already shown that $n(\cl)=1$. By \eqref{282}, $\dpr{\cl^{-1}\vp}{\vp}<0$ if and only if $\cg(\kappa)>0$. The function $\cg$ is plotted in Figure \ref{fig:10}, which shows that $3.6<\cg(\kappa)<4$ for all $\kappa\in (0,1)$. This completes the proof of \eqref{270}, whence by Corollary \ref{cor:20}, $\cl|_{\{\vp\}^\perp}\geq 0$, and the semi-simple waves are spectrally stable.
\end{proof}

\section{Proof of Theorem \ref{d:theo:20}}
\label{sec:5}
 
The existence proof for the waves claimed in Theorem \ref{d:theo:20} runs in parallel with the periodic case. Specifically, we consider the function space 
$$
X:=H^1(\rone)\times L^2(\rone), \ \ \|(h,k)\|_{X}=\|h\|_{H^1(\rone)}+\|k\|_{L^2(\rone)}.
$$
The relevant variational problem is again similar to \eqref{40}\footnote{with the important difference that the functions are no longer required to have mean zero}, namely
\begin{equation}
	\label{d:40}
	\begin{cases}
		J[u,v]:=\int_{-\infty}^{+\infty}\((u')^2-u^3- u v^2 - 2b u v - 3a u^2-a v^2\) dx\to \min \\
		\\
		I[u,v]:=\int_{-\infty}^{+\infty} (u^2+v^2) dx=\la, \ \ (u,v)\in X,
	\end{cases}
\end{equation}
	and  the function 
	$$
	m(\la)=\inf\limits_{I[u,v]=\la} J[u,v].
	$$
Introduce the quadratic and the cubic parts of $J$, 
$$
P_0[u,v]:=\int_{\rone} \((u')^2-2buv-3au^2-av^2\) dx, \ \ K[u,v]:=-\int_{\rone} (u^3+uv^2) dx,
$$
so that $J=P_0+K$. Note that \eqref{47} remains valid, in the form 
$$
J[u,v]\geq \f{1}{2}\|u'\|^2-C_0, \ \ C_0=C_0(\la, a,b).
$$
 Indeed, by the Gagliardo-Nirenberg inequality 
$$
\|u\|_{L^\infty(\rone)}^2\leq 2 \|u\|\|u'\|
$$
and by Young's inequality, we have for $I[u,v]=\la$, 
$$
|K[u,v]|\leq \la\|u\|_{L^\infty}\leq \sqrt{2}\la^{\f{5}{4}}\|u'\|^{\f{1}{2}}\leq \f{1}{2}\|u'\|^2+C\la^{\f{5}{3}}. 
$$
Thus, the variational problem \eqref{d:40} is well-posed for all $\la>0$, i.e. $m(\la)>-\infty$, and minimizing sequences are bounded in $X$.
	
	Next, we shall need the notion of decreasing rearrangements for functions $f:\rone\to \rone$. Specifically, given a measurable $f$, vanishing at infinity, its rearrangement $f^*:\rone\to \rone_+$ is the even, non-negative function, non-increasing on $(0,\infty)$, with the same distribution function, i.e.
$$
|\{x\in \rone: |f(x)|>\si\}|=|\{x\in \rone: f^*(x)>\si\}|
$$
for all $\si>0$.  The notion of bell-shaped function can now be expressed simply as $f^*=f$. Note that $\|u\|_{L^p}=\|u^*\|_{L^p}$. 
	
	 We also record the classical inequalities, due to P\'olya and Szeg\H{o}, and to Hardy and Littlewood, respectively, see \cite[Lemma 7.17, Theorem 3.4]{LL},
	\begin{equation}
		\label{d:60} 
		\|u'\|_{L^2(\rone)}\geq \|(u^*)'\|_{L^2(\rone)}, \ \ \int_{\rone}  u v\leq \int_{\rone}  u^* v^*.
	\end{equation}
We will also use the elementary facts $(v^2)^*=(v^*)^2$ and $\int u^3\leq \int |u|^3=\int (u^*)^3$, whence by \eqref{d:60}, 
$$
\int uv^2\leq \int |u| v^2\leq \int u^*(v^*)^2.
$$
	One immediate observation is that due to \eqref{d:60} and the assumption $b>0$, we have that $I[u,v]=I[u^*, v^*]$, while 
	$$
	J[u,v]\geq J[u^*, v^*], 
	$$
In other words, it suffices to consider the variational problem \eqref{d:40} on the set of bell-shaped $u,v$. Moreover, if $(u,v)$ is a constrained minimizer, then so is $(u^*,v^*)$, and the same holds for the problem \eqref{d:80} below, as $\|(v^*)'\|\leq \|v'\|$.

We now record the key properties of the function $m$, which rule out the loss of mass at infinity. Introduce 
$$
A:=\begin{pmatrix} -3a & -b\\ -b & -a\end{pmatrix}, \ \ \mu_0:=-2a-\sqrt{a^2+b^2},
$$
so that $\mu_0$ is the smallest eigenvalue of the symmetric matrix $A$. With
$$
P_\eps[u,v]:=P_0[u,v]+\eps\|v'\|^2,
$$
we have $J_\eps=P_\eps+K$, where $J_\eps$ is introduced in \eqref{d:80} below, and since $\dpr{A\xi}{\xi}\geq \mu_0|\xi|^2$, $\xi\in \rone^2$,
\begin{equation}
	\label{d:61}
	P_\eps[u,v]\geq \|u'\|^2+\eps\|v'\|^2+\mu_0 I[u,v]\geq \mu_0 I[u,v].
\end{equation}
Also, for every bell-shaped $f\in L^2(\rone)$, we have $2|x|f^2(x)\leq \int_{-|x|}^{|x|} f^2(y) dy$, whence 
\begin{equation}
	\label{d:63}
	|f(x)|\leq \f{\|f\|}{\sqrt{2|x|}}, \ \ x\neq 0.
\end{equation}
In particular, by the Arzel\`a-Ascoli theorem, every sequence of bell-shaped functions, which is bounded in $H^1(\rone)$, has a subsequence, which converges uniformly on $\rone$, and also strongly in $L^p(\rone)$, $p>2$. 
\begin{lemma}
	\label{d:le:30}
	Let $a\in \rone$, $b>0$, $\la>0$ and $0\leq \eps\leq 1$, where we use the convention $J_0=J$, $m_0=m$. Then, 
	\begin{equation}
		\label{d:62}
		m_\eps(\la)<\mu_0\la. 
	\end{equation}
	Moreover, the function $f_\eps(\la):=m_\eps(\la)-\mu_0\la$ is strictly decreasing on $(0,\infty)$. 

	Finally, let $\Phi$ be a constrained minimizer of $m_\eps(\la)$, with a Lagrange multiplier $c$. That is, $I[\Phi]=\la$, $J_\eps[\Phi]=m_\eps(\la)$, and $J_\eps'(\Phi)\eta+2c\dpr{\Phi}{\eta}=0$ for all $\eta\in X_1$ (for all $\eta\in X$, if $\eps=0$). Then, 
	\begin{equation}
		\label{d:65}
		c>-\mu_0=2a+\sqrt{a^2+b^2}. 
	\end{equation}
	In particular, $c-a>0$, and the matrix $c\, Id+A=\begin{pmatrix} c-3a & -b\\ -b & c-a\end{pmatrix}$ is positive definite.
\end{lemma}
\begin{proof}
	The vector $e=(e_1, e_2):=(b, \sqrt{a^2+b^2}-a)$ is an eigenvector of $A$, corresponding to $\mu_0$, and $e_1, e_2>0$. Fix a bell-shaped $g\in C^\infty_0(\rone)$, $\|g\|=1$, and let $g_L(x):=L^{-\f{1}{2}}g(\f{x}{L})$, $(u,v):=\theta_0(e_1 g_L, e_2 g_L)$, where $\theta_0^2|e|^2=\la$. Then, $I[u,v]=\la$ and 
	$$
	J_\eps[u,v]=\mu_0\la+\theta_0^2(e_1^2+\eps e_2^2)\|g'\|^2 L^{-2}-\theta_0^3 e_1|e|^2\(\int g^3 dx\) L^{-\f{1}{2}}<\mu_0\la+\f{c_1}{L^4}-\f{c_2}{L}<\mu_0\la, 
	$$
	for all large enough $L$. This is \eqref{d:62}. 
	
	Next, fix $\theta>1$,  $\de>0$, and $w$, so that  $I[w]=\la$ and $J_\eps[w]<m_\eps(\la)+\de$. By \eqref{d:61}, 
	$$
	K[w]=J_\eps[w]-P_\eps[w]\leq f_\eps(\la)+\de.
	$$
	 Since $I[\sqrt{\theta}w]=\theta\la$, 
	$$
	m_\eps(\theta\la)\leq J_\eps[\sqrt{\theta}w]=\theta J_\eps[w]+(\theta^{\f{3}{2}}-\theta)K[w]\leq \theta(m_\eps(\la)+\de)+(\theta^{\f{3}{2}}-\theta)(f_\eps(\la)+\de).
	$$
	Letting $\de\to 0+$ and subtracting $\mu_0\theta\la$, we obtain $f_\eps(\theta\la)\leq \theta^{\f{3}{2}}f_\eps(\la)$, which is less than $f_\eps(\la)$, since $f_\eps(\la)<0$ by \eqref{d:62}.

	It remains to show \eqref{d:65}. Note 
	$$
	J_\eps'(\Phi)\Phi=2P_\eps[\Phi]+3K[\Phi].
	$$
	 Taking $\eta=\Phi$ in the Lagrange multiplier relation, and using $J_\eps[\Phi]=P_\eps[\Phi]+K[\Phi]=m_\eps(\la)$, we obtain 
	$$
	-2c\la=J_\eps'(\Phi)\Phi=2P_\eps[\Phi]+3K[\Phi]=3m_\eps(\la)-P_\eps[\Phi].
	$$
	By \eqref{d:61} and \eqref{d:62}, 
	$$
	-2c\la\leq 3m_\eps(\la)-\mu_0\la<2\mu_0\la,
	$$
	which is \eqref{d:65}. Next, as $b>0$, $\sqrt{a^2+b^2}>|a|$, whence $c-a>a+\sqrt{a^2+b^2}>0$. Finally, the eigenvalues of $c\, Id+A$ are $c+\mu_0>0$ and $c-2a+\sqrt{a^2+b^2}>c+\mu_0>0$.
\end{proof}

	Next task is to analyze the approximate constrained variational problems, similar to \eqref{80}. 
		\subsection{Approximate variational problem}
	Let 
	\begin{equation}
		\label{d:80}
		\begin{cases}
			J_\eps[u,v]:= \int_{\rone}  \(\eps (v')^2 +(u')^2-u^3- u v^2 - 2b u v - 3a u^2-a v^2\) dx\to \min \\
			I[u,v]=\la, \ \ (u,v)\in X,
		\end{cases}
	\end{equation}
	Define 
	$$
	m_\eps(\la)=\inf\limits_{I[u,v]=\la} J_\eps[u,v]
	$$
	Note that for \eqref{d:80}, we can apply the same reasoning as above to conclude that all can be reduced to the set of bell-shaped functions.  We have, as before 
	\begin{proposition}
		\label{d:le:40}
		Let $a\in \rone$, $b>0$, $\la>0$. Then, 
		\begin{itemize}
			\item For every $0<\eps\leq 1$, \eqref{d:80} has  minimizers $\Phi_\eps=(\vp_\eps, \psi_\eps)\in X$, where both $\vp_\eps, \psi_\eps$ are bell-shaped.  In addition, 
			there is $C$, independent of $\eps\in (0,1]$, so that 
			\begin{equation}
				\label{d:3cl}
				\|\vp_\eps'\|+\eps\|\psi_\eps'\|^2+|c_\eps|\leq C.
			\end{equation}
			\item There is $c=c_\eps\in \rone$, so that 
			\begin{equation}
				\label{d:84}
				\left\{ \begin{array}{ll}
					(3a-c)\varphi_\eps+b \psi_\eps+\frac{3}{2}\varphi_\eps^2+\varphi_\eps''+\frac{1}{2}\psi_\eps^2=0\\
					\\
					\eps\psi_\eps''+(a-c+\vp_\eps)\psi_\eps+b \vp_\eps=0, \end{array} \right., \ \ x\in\rone
			\end{equation}
			\item The linearized operator 
			$$
			\ch_\eps=\begin{pmatrix} -\partial_x^2+(c-3a)-3\varphi_\eps & -(b+\psi_\eps)\\ -(b+\psi_\eps) & -\eps\p_x^2+ c-a-\varphi_\eps \end{pmatrix}|_{\{\Phi_\eps\}^\perp}\geq 0. 
			$$
			More precisely, for all $\eta\in X_1:=H^1(\rone)\times H^1(\rone)$, with $\dpr{\eta}{\Phi_\eps}=0$,
				\begin{equation}
				\label{d:845}
				\dpr{\ch_\eps \eta}{\eta}\geq 0.
			\end{equation}
			\item $\lim_{\eps\to 0+} m_\eps(\la)=m(\la)$. 
		\end{itemize}
	\end{proposition}
	\begin{proof}
		 
By the bound on $K$ above, $J_\eps[u,v]\geq \f{1}{2}\|u'\|^2+\eps\|v'\|^2-C_0$, and \eqref{d:3cl} follows exactly as \eqref{3cl} in the proof of Proposition \ref{le:40}. By the discussion above, there is a minimizing sequence $\Phi_n=(u_n, v_n)$ of bell-shaped functions, which is bounded in $X_1$. After passing to a subsequence, $\Phi_n\rightharpoonup \Phi_\eps$ weakly in $X_1$, and by \eqref{d:63}, $\Phi_n\rightrightarrows \Phi_\eps$ on $\rone$. Clearly, $\Phi_\eps$ is bell-shaped.
	
	 Let $(r_n, s_n):=\Phi_n-\Phi_\eps\rightharpoonup 0$. As $P_\eps$ and $I$ are quadratic forms, 
$$
P_\eps[\Phi_n]=P_\eps[\Phi_\eps]+P_\eps[r_n, s_n]+o(1), \ \ I[\Phi_n]=I[\Phi_\eps]+I[r_n, s_n]+o(1), 
$$
while, by the uniform convergence and the $L^2$ bounds, $K[\Phi_n]\to K[\Phi_\eps]$. So, by \eqref{d:61}, with $\la_1:=I[\Phi_\eps]$,
\begin{equation}
	\label{d:64}
	m_\eps(\la)=\lim_n J_\eps[\Phi_n]\geq J_\eps[\Phi_\eps]+\mu_0(\la-\la_1).
\end{equation}
Note that by the semi-continuity of the norm with respect to weak convergence $\la_1\leq \la$. We show that $\la_1=\la$, which incidentally implies $\lim_n \|\Phi_n-\Phi_\eps\|_{L^2}=0$. 

Indeed, if $\la_1=0$, then $\Phi_\eps=0$ and \eqref{d:64} contradicts \eqref{d:62}. If $0<\la_1<\la$, then clearly $J_\eps[\Phi_\eps]\geq m_\eps(\la_1)$, and \eqref{d:64} reads $f_\eps(\la)\geq f_\eps(\la_1)$, in contradiction with Lemma \ref{d:le:30}. Thus, $\la_1=\la$, and by \eqref{d:64}, $\Phi_\eps$ is a minimizer. 

The Euler-Lagrange equations \eqref{d:84}, the property \eqref{d:845} and $\lim_{\eps\to 0+} m_\eps(\la)=m(\la)$ are obtained exactly as in the proof of Proposition \ref{le:40}. The only difference is that the test functions $\eta\in X_1$ need not have mean zero, whence the constants of integration vanish, $M_\eps=N_\eps=0$.
	\end{proof}
	
	\subsection{Taking the limit $\eps\to 0+$}

\begin{proposition}
	\label{d:prop:18}
	Let $a\in \rone$, $b>0$, $\la>0$, let $\Phi_\eps=(\vp_\eps,\psi_\eps)$ be the bell-shaped minimizers of Proposition \ref{d:le:40}, and let $\eps_j\to 0+$. Then, there is a subsequence (not relabeled), $\Phi=(\vp,\psi)$ and $c\in \rone$, so that 
	$$
	\vp_{\eps_j}\to \vp \ \ \textup{in} \ \ H^1(\rone), \ \ \ \psi_{\eps_j}\to \psi \ \ \textup{in} \ \ L^2(\rone), \ \ \ c_{\eps_j}\to c, 
	$$
	and $\Phi$ is a bell-shaped constrained minimizer of \eqref{d:40}. Moreover, $\vp,\psi\in C^\infty(\rone)\cap H^1(\rone)$ are positive, even and strictly decreasing on $(0,\infty)$, they satisfy \eqref{d:2.4}, and 
	\begin{equation}
		\label{d:110}
		c-a-\vp(x)\geq c-a-\vp(0)>0, \ \ x\in \rone, \ \ \textup{whence} \ \ \psi=\f{b\vp}{c-a-\vp}.
	\end{equation}
	In addition, $c>2a+\sqrt{a^2+b^2}$.
\end{proposition}
\begin{proof}
	By \eqref{d:3cl} and \eqref{d:63}, we may select a subsequence $\eps_n$, along which $c_{\eps_n}\to c$, $\vp_{\eps_n}\rightharpoonup \vp$ weakly in $H^1$ and uniformly on $\rone$, and $\psi_{\eps_n}\rightharpoonup \psi$ weakly in $L^2$. Since the $\psi_{\eps_n}$ are bell-shaped and, by \eqref{d:63}, uniformly bounded on $\{|x|\geq \de\}$ for each $\de>0$, by Helly's selection theorem we may also assume that $\psi_{\eps_n}\to \psi$ a.e. In particular, $\vp, \psi$ are bell-shaped. As in the periodic case, $\psi_{\eps_n}^2 dx\rightharpoondown \psi^2 dx+\si$ in the weak$*$ sense of Radon measures on $\rone$ (i.e. tested with continuous, compactly supported $\chi$), with $\si\geq 0$. Passing to the limit in \eqref{d:84} in $\cd'(\rone)$, exactly as in the proof of Proposition \ref{prop:18}, we obtain 
	\begin{equation}
		\label{d:88}
		\begin{cases}
			\vp''+(3a-c)\vp+\f{3}{2}\vp^2+b\psi+\f{1}{2}\psi^2+\f{1}{2}\si=0 \ \ \textup{in} \ \ \cd'(\rone), \\
			(a-c+\vp)\psi+b\vp=0 \ \ \textup{a.e.}
		\end{cases}
	\end{equation}
	In particular, $\vp''$ is a locally finite measure, whence $\vp'\in BV_{loc}(\rone)$ and $\vp$ is locally Lipschitz. In addition, the proof of \eqref{152} applies verbatim, and it yields 
	\begin{equation}
		\label{d:152}
		q[\eta,\eta]\geq 0, \ \ \textup{for all} \ \ \eta\in X_1: \dpr{\eta}{\Phi}=0,
	\end{equation}
	where $q$ is given by \eqref{150}, with the integrals taken over $\rone$. 
	
	We first show that $\vp\not\equiv 0$. Indeed, otherwise $\|\vp_{\eps_n}\|_{L^\infty}\to 0$, whence
$$
|K[\Phi_{\eps_n}]|\leq \la\|\vp_{\eps_n}\|_{L^\infty}\to 0.
$$
Since $J\leq J_{\eps_n}$, \eqref{d:61} and Proposition \ref{d:le:40} yield 
	$$
	\mu_0\la\leq \liminf_n \(P_0[\Phi_{\eps_n}]+K[\Phi_{\eps_n}]\)=\liminf_n J[\Phi_{\eps_n}]\leq \lim_n m_{\eps_n}(\la)=m(\la),
	$$
	in contradiction with \eqref{d:62}. As $\vp$ is bell-shaped, it follows that $\max\vp=\vp(0)>0$. 
	
	Next, we show \eqref{d:110}. Taking $\eta=(0,k)$ in \eqref{d:152}, with $k\in C^\infty_0(I_0)$, $\dpr{k}{\psi}=0$, where $I_0$ is an interval, on which $c-a-\vp<0$, shows, as in the proof of Proposition \ref{prop:18}, that $c-a-\vp\geq 0$. 
	
	Assume now that $c-a-\vp(x_0)=0$ for some $x_0$. Combining this with the inequality, $c-a-\vp\geq 0$, it follows that  $\vp(x_0)=\max \vp(x)$. So, on some open interval $I_0\ni x_0$, 
	$$
	|c-a-\vp(x)|=|\vp(x)-\vp(x_0)|\leq L|x-x_0|.
	$$
	 By the second equation in \eqref{d:88}, $|\psi(x)|\geq \f{A}{L|x-x_0|}$ a.e. on $I_0$, which is incompatible with $\psi\in L^2$. Note that, in contrast with the periodic case, the constant of integration in \eqref{d:88} vanishes, so that the degenerate scenario $N-b\vp(x_0)=0$ does not occur. Hence, 
	 $$
	 c-a-\vp\geq c-a-\vp(0)>0,
	 $$
	 and 
	 $$
	 \psi=\f{b\vp}{c-a-\vp}.
	 $$ 
	Next, we show that $\si=0$. The proof proceeds similar to the periodic case, except we need to keep the compact support properties. Fix $\chi\in C^\infty_0(\rone)$, $\chi\geq 0$, and test the second equation in \eqref{d:84} with $\chi\psi_{\eps_n}$. We obtain 
	$$
	\eps_n\int \chi(\psi_{\eps_n}')^2 dx+\eps_n\int \chi'\psi_{\eps_n}\psi_{\eps_n}' dx+\int \chi (c_{\eps_n}-a-\vp_{\eps_n})\psi_{\eps_n}^2 dx-b\int \chi\vp_{\eps_n}\psi_{\eps_n} dx=0.
	$$
	For the second term,  
	$$
	\eps_n\int \chi'\psi_{\eps_n}\psi_{\eps_n}' dx\leq \sqrt{\eps_n}\|\chi'\|_{L^\infty}\sqrt{\la}\(\eps_n\|\psi_{\eps_n}'\|^2\)^{\f{1}{2}}\to_n 0.
	$$
	 Passing to the limit, and comparing with the second equation in \eqref{d:88}, tested with $\chi\psi$, we get 
	$$
	\limsup_n \eps_n\int \chi(\psi_{\eps_n}')^2 dx+\int \chi(c-a-\vp) d\si=0.
	$$
	As $c-a-\vp>0$, it follows that $\si=0$ on $supp\, \chi$, whence $\si=0$. 
	
	Next, we show that $I[\Phi]=\la$. Let $(r_n, s_n):=\Phi_{\eps_n}-\Phi\rightharpoonup 0$. As in the proof of Proposition \ref{d:le:40}, 
	$$
	P_0[\Phi_{\eps_n}]=P_0[\Phi]+P_0[r_n, s_n]+o(1), \ \ I[\Phi_{\eps_n}]=I[\Phi]+I[r_n, s_n]+o(1),
	$$
	while, by the uniform convergence of $\vp_{\eps_n}$ and $\psi_{\eps_n}\rightharpoonup \psi$, 
	$$
	K[\Phi_{\eps_n}]=K[\Phi]-\int \vp s_n^2 dx+o(1). 
	$$
	Since $\si=0$, we have $s_n^2 dx=(\psi_{\eps_n}^2-\psi^2-2\psi s_n) dx\rightharpoondown 0$ in the weak$*$ sense of Radon measures, and as $\vp(x)\to 0$, as $|x|\to \infty$, $\int \vp s_n^2 dx\to 0$. Recall that
$$
m(\la)\leq J[\Phi_{\eps_n}]\leq m_{\eps_n}(\la)\to m(\la).
$$
So, by \eqref{d:61}, with $\la_1:=I[\Phi]>0$, 
	$$
	m(\la)=\lim_n J[\Phi_{\eps_n}]\geq J[\Phi]+\mu_0(\la-\la_1),
	$$
	and, as in the proof of Proposition \ref{d:le:40}, Lemma \ref{d:le:30} rules out $\la_1<\la$. Thus, $I[\Phi]=\la$, whence $\Phi_{\eps_n}\to \Phi$ in $L^2$, and $J[\Phi]\leq m(\la)$, that is $\Phi$ is a constrained minimizer of \eqref{d:40}. As in the end of the proof of Proposition \ref{prop:18}, it follows that $\vp_{\eps_n}\to \vp$ in $H^1$. 
	
	Finally, since $\si=0$, \eqref{d:88} becomes \eqref{d:2.4}. As $c-a-\vp\geq c-a-\vp(0)>0$, the bootstrapping argument of Proposition \ref{prop:19} gives $\vp,\psi\in C^\infty(\rone)$, while 
	\begin{equation}
		\label{p:20} 
			\psi'=\f{b(c-a)\vp'}{(c-a-\vp)^2}\in L^2,
	\end{equation}
	hence, recalling that $c-a-\vp(x)\geq \delta>0$,   $\psi\in H^1(\rone)$. Next, plugging $\psi=\f{b\vp}{c-a-\vp}$ in the first equation of \eqref{d:2.4}, we obtain 
	$$
	\vp''=F(\vp),
	$$
	 where $F:(-\infty, c-a)\to \rone$ is smooth, and $F(0)=0$. If $\vp(x_1)=0$ for some $x_1$, then $\vp\equiv 0$ on $[x_1,\infty)$, since $\vp$ is bell-shaped, whence $\vp(x_1)=\vp'(x_1)=0$, and by the uniqueness for the Cauchy problem, $\vp\equiv 0$, a contradiction. 
	 
	 So, $\vp>0$. If $\vp'(x_1)=0$ for some $x_1>0$, then either $\vp''(x_1)=F(\vp(x_1))=0$, so $\vp\equiv \vp(x_1)>0$, in contradiction with $\lim_{x\to\infty}\vp(x)=0$, or $\vp''(x_1)=F(\vp(x_1))\neq 0$ and then $x_1$ is a strict local extremum of $\vp$, in contradiction with the monotonicity of $\vp$ on $(0,\infty)$. Thus, $\vp'<0$ on $(0,\infty)$. Also, by \eqref{p:20} (recalling $b>0, c>a$), we have that $\psi$ is also strictly decreasing on $(0, +\infty)$.   
	 
	  Finally, since $\Phi$ is a constrained minimizer of \eqref{d:40}, and \eqref{d:2.4} is exactly the Lagrange multiplier relation $J'(\Phi)\eta+2c\dpr{\Phi}{\eta}=0$, $\eta\in X$, Lemma \ref{d:le:30}, with $\eps=0$, yields 
	 $$
	 c>2a+\sqrt{a^2+b^2}. 
	 $$
	 
\end{proof}

	\subsection{Stability of the homoclinic waves}

Let $\Phi=(\vp,\psi)$ and $c$ be as in Proposition \ref{d:prop:18}, and let $\ch$ be the operator in \eqref{d:5.3}. 
\begin{lemma}
	\label{d:le:78}
	For all $\eta\in X$, with $\dpr{\eta}{\Phi}=0$, we have $\dpr{\ch\eta}{\eta}\geq 0$, in the sense of quadratic forms. 
\end{lemma}
\begin{proof}
	As $|\int uv^2|\leq \|u\|_{L^\infty}\|v\|^2$, we have $J\in C^\infty(X)$. Since $\Phi$ is a constrained minimizer of \eqref{d:40}, the argument for \eqref{845}, with $\eps=0$ and $X$ in place of $X_1$, yields
$$
J'(\Phi)\eta+2\tilde{c}\dpr{\Phi}{\eta}=0,
$$
$\eta\in X$, and $\dpr{\ch\eta}{\eta}\geq 0$ for all $\eta\in X$, $\eta\perp \Phi$, where $\ch$ is as in \eqref{d:5.3}, with $\tilde{c}$ in place of $c$. On the other hand, \eqref{d:2.4} means exactly $J'(\Phi)\eta+2c\dpr{\Phi}{\eta}=0$, $\eta\in X$. Thus, $(\tilde{c}-c)\Phi=0$, whence $\tilde{c}=c$. 
\end{proof}
Differentiating \eqref{d:2.4}, we obtain $\ch[\Phi']=0$. We now apply Proposition \ref{cor:10}, with $\cq=\ch$ and $\eta=\Phi$. By Lemma \ref{d:le:78}, the eigenvalue problem \eqref{d:5.2} is spectrally stable. This, together with Proposition \ref{d:prop:18}, completes the proof of Theorem \ref{d:theo:20}.


\end{document}